\documentclass[pmlr]{jmlr}

\usepackage{rotating}% for sideways figures and tables
\usepackage{longtable}% for long tables

\usepackage{booktabs}
\usepackage[load-configurations=version-1]{siunitx} % newer version
\theorembodyfont{\upshape}
\theoremheaderfont{\scshape}
\theorempostheader{:}
\theoremsep{\newline}

\jmlrvolume{}
\firstpageno{1}
\jmlryear{2026}
\jmlrworkshop{Symmetry and Geometry in Neural Representations}

\title[Transient Amplification in Kernelized Koopman for Neural Dynamics]{Kernelized Koopman Representation Geometry Governs Transient Amplification in Neural Dynamical Systems}

   \author{\Name{Himanshu Singh} \Email{hfs5641@psu.edu}\\
   \addr Department of Meteorology and Atmospheric Science\\
   College of Earth and Mineral Sciences\\
   The Pennsylvania State University\\
   University Park, PA 16802, USA\\
   OpenReview: \url{https://openreview.net/forum?id=ZKhFhmuyuq}\\
   {CODES: \url{https://github.com/himanshuvnm}}
}
\usepackage{bm,nicefrac}
\usepackage{mathtools}
\usepackage{mathrsfs}
\usepackage{booktabs}
\usepackage{multirow}
\usepackage{cleveref}

\usepackage{array}

\newcommand\numberthis{\addtocounter{equation}{1}\tag{\theequation}}

\newcommand{\rmd}{\mathrm{d}}

\newcommand{\G}{\mathbf{G}}

\usepackage{tikz}
\usetikzlibrary{arrows.meta,positioning}

\begin{document}

\maketitle

\begin{abstract}
We study how kernel representation geometry shapes finite-time behavior in the Koopman surrogates of neural dynamical systems. Although data-driven algorithms to reconstruct such transfer operators, in particular, Koopman operators, are common, their issue of producing correlation-based transient amplification remains largely unexplored. This phenomenon is due to the kernel-induced representation geometry on the Koopman operator from the corresponding reproducing kernel Hilbert space (RKHS) and is not apparent from the spectrum alone. We quantify this framework with the help of finite-time operator growth, pesudospectral analysis, and the Kreiss constant and apply them to three neural dynamical systems. Across these systems, different kernel representations produce markedly different finite-time amplification and pseudospectral behavior despite being trained on the same underlying dynamics. Our results demonstrate the existence of kernel hierarchy in four kernels for the Koopman operator representation inside respective RKHSs, and therefore those Koopman surrogates are not representation neutral. Our analysis can serve as a practical tool for assessing kernel Koopman models of neural dynamical systems before they are employed for prediction or perturbation-response analysis. 
\end{abstract}
\begin{keywords}
Neural Dynamics, Transient Amplification, Kernel Representation Geometry
\end{keywords}

\section{Introduction}\label{sec:intro}
The Koopman operator methods have been emerging as a popular data-driven modeling methods of neural dynamical systems \citep{sekizawa2026koopman,tang2026structure,cowan2016wilson}. The Koopman operator \citep{koopman1931hamiltonian,brunton2021modern} recasts the evolution of nonlinear dynamics into linearly evolving observables. Due to the rich practical importance of this operator theoretic framework, research around compact representation of the Koopman operator has become abundant; for example \citep{schmid2010dynamic,colbrook2022foundations,colbrook2023mpedmd,colbrook2023residual,lusch2018deep,korda2018convergence,williams2015data,MatthewO.Williams2015JournalofComputationalDynamics,das2021reproducing}. The finite representations of the Koopman operators is typically accompanied by its eigenvalues and eigenfunctions that essentially encodes the governing features (spatial and temporal) of dynamical systems. Therefore, to extract meaningful information, it is imperative to have a prior understanding of how these representations will cast the Koopman operators. 

Of such compact representation methods, \emph{Kernel Extended Dynamic Mode Decomposition} (KEDMD) \citep{MatthewO.Williams2015JournalofComputationalDynamics,kawahara2016dynamic} provides a promising and attractive perspective because of their unique ability to capture dynamic measurements when the state space is huge. However, this attractive approach conceals a consequential modeling decision for the dynamical systems. Since every kernel has a unique correspondence to its native RKHS \citep{aronszajn1950theory,wendland2005scattered}, therefore, the resulting approximation of the Koopman operators inside the respective RKHS is impacted by its function spaces and the geometry of the norm topology. 

In such a setting, most literature, such as \citep{conradie2026trustworthy,doi:10.1137/24M1650120,sinha2020robust,kostic2023sharp} and etc. inquires about superficial but important aspects such as whether the representation improves the prediction, operator reconstruction, invariant-subspace approximation, or spectral accuracy. In contrast to this, \emph{our} paper discusses a subtle and deep concern when such kernelized Koopman representations are employed for the neural dynamical systems. These concerns are based on the finite-time operator growth when the kernelized Koopman representation is employed, which leads to the formation of a transient amplification phenomenon even when the spectrum of the operator appears benign. From an ML perspective, this indicates a profound notion of \emph{representation quality}, where two representations should not be regarded as dynamically interchangeable simply because they describe the same training trajectories or possess similar spectra. 

\paragraph{Contribution:}
1) We show the transient amplification phenomena (Proposition \ref{prpstn_mech_bound}) for the kernelized representation of the Koopman operator through KEDMD correlations in three standard neural dynamical systems (\sectionref{sec:exp}). 2) We show the existence of a kernel hierarchy with the use of four kernel functions. 3) We quantify this phenomenon with the use of pseudospectral analysis and the Kreiss constant (Theorem \ref{prpstn_8}). 

\begin{table*}[t]
\centering
\caption{Neural dynamical systems for kernel representation study. Refer to Appendix \ref{sec:neur_dyn} for the mathematical equations and parameters of these systems.}
\label{tab:neural_systems}

\footnotesize
\setlength{\tabcolsep}{3pt}
\renewcommand{\arraystretch}{1.15}

\begin{tabular}{
@{}
p{0.15\textwidth}
p{0.10\textwidth}
p{0.31\textwidth}
p{0.36\textwidth}
@{}
}
\toprule
\textbf{System}
&
\textbf{Scale}
&
\textbf{Dynamical regime}
&
\textbf{Reference}
\\
\midrule
Linear E--I & Population & Stable non-normal excitatory inhibitory dynamics & Controlled benchmark inspired by classical E--I population dynamics \cite{wilson1972excitatory}.
\\[2pt]

Wilson--Cowan & Population & Nonlinear excitatory--inhibitory dynamics near a stable equilibrium & Canonical neural-population model of \cite{wilson1972excitatory}.
\\[2pt]

FitzHugh--Nagumo & Single neuron & Stable fast--slow excitable dynamics & Reduced neuronal excitability model of \cite{fitzhugh1961impulses,nagumo1962active}.
\\

\bottomrule
\end{tabular}

\end{table*}

\paragraph*{Problem Statement:} 
After reviewing the necessary background in \sectionref{sec:kernel_rep}, we ask that, given the neural data, determine when the KEDMD surrogate \eqref{eq_9} produces model correlations $C_f^{(\lambda)}(t)=v^*\G_\lambda A_\lambda^t v$ that exhibit  transient amplification relative to the true correlations defined in \eqref{eq_corr}. Then, considering the four standard kernels (\figureref{fig:kernel_geometry}), characterize this instability in terms of kernel-induced geometry, induced operator growth, pseudospectral inflation, and the Kreiss constant of the normalized surrogate $\widetilde A_\lambda=\G_\lambda^{1/2}A_\lambda \G_\lambda^{-1/2}.$

\paragraph{Notation:} We denote $\mathbb N/\mathbb R/\mathbb C$ as natural numbers, real numbers, and complex numbers, respectively. $L^2(\mu)$ is a Hilbert space with reference measure $\mu$ that contains square integrable functions defined over a Euclidean domain with the traditional inner product $\langle f,g\rangle_\mu=\int f(x)g(x)\rmd\mu(x)$. Unless otherwise specified, we have reserved $t$ to signify the discrete time step value ($t\in\mathbb N$) and $I$ as the \emph{identity operator}. For a square matrix $A$, $\sigma(A)$ denotes its spectrum, $\sigma(A)\coloneqq\{z\in\mathbb C:\det(zI-A)=0\},$ and, for $\varepsilon>0$, its $\varepsilon$-pseudospectrum is $\sigma_\varepsilon(A) \coloneqq \{z\in\mathbb C: \|(zI-A)^{-1}\|_2>\varepsilon^{-1}\}$. 

\section{Kernel Representation Geometry for Koopman Dynamics}\label{sec:kernel_rep}
\subsection{The Koopman operator for Dynamical Systems}
Let $\Omega\subset\mathbb{R}^d$ be an open domain and consider $\bm F:\Omega\to\mathbb{R}^d$ as follows:
\begin{align}\label{eq_1}
    x_{n+1}=\bm F(x_n)
\end{align}
with $n\in\mathbb{N}\cup\{0\}$. The discrete dynamical system in \eqref{eq_1} can be inferred from ODE $\dfrac{\rmd}{\rmd t} {x}(t)=\bm f(x(t))$ where $x(t)\in\Omega$ represents the dynamical state at time $t\geq0$ and $\bm f:\Omega\to\mathbb{R}^d$ is a locally Lipschitz map. The dynamic flow $\bm F$ naturally induces the associated linear Koopman operator defined as follows.

\begin{definition}\label{dfn_Koopman}
    Let $(\Omega,\mathcal{B},\mu)$ be a measurable space, and let $\bm F:\Omega\to\mathbb{R}^d$ as defined in \eqref{eq_1}. The Koopman operator denoted by $U$ with the underlying dynamic symbol $\bm F$ acts on smooth \emph{observables} \(f:\Omega\to \mathbb{C}\) by \emph{composition} with $\bm F$,
\begin{align}\label{eq_Koopman}
    (Uf)(x)\coloneqq f\circ\bm F(x).
\end{align} 
\end{definition}
%Intuitively, $U f$ in \eqref{eq_Koopman} is a new scalar function that yields the value of $f$ ``\emph{one step in the future.}" The Koopman operator in \eqref{eq_Koopman} is \emph{linear} satisfying $U(\alpha f_1+\beta f_2)=(\alpha f_1+\beta f_2)\circ \bm F=\alpha f_1\circ \bm F + \beta f_2\circ\bm F = \alpha Uf_1+\beta Uf_2$. This property still holds even if $\bm F$ is nonlinear, and therefore this allows to decompose dynamics $\bm F$ into linearly evolving coordinates, which arises through the spectral decomposition \citep{conway1994course,mezic2005spectral}. 

%\begin{definition}\label{dfn_Koop_eigen}
%    An observable $\varphi:\Omega\to\mathbb{C}$ is called an eigenfunction of the Koopman operator $U$ if it satisfies $U\varphi=\lambda\varphi$ where $\lambda\in\mathbb{C}$ is the eigenvalue of $U$. 
%\end{definition}

An observable $\varphi:\Omega\to\mathbb{C}$ is called an \emph{eigenfunction} of the Koopman operator $U$ if it satisfies $U\varphi=\xi\varphi$ where $\xi\in\mathbb{C}$ is the eigenvalue of $U$. When $\mu$ has invariant probability distributions (\emph{measure preserving} \citep{lasota2013chaos}), i.e. $\mu(\bm F^{-1}(B))=\mu(B)$ for all $B\in\mathcal{B}$, then $U:L^2(\mu)\to L^2(\mu)$ is a \emph{unitary} operator, and then $\xi\in\mathbb{T}\coloneqq\{z\in\mathbb{C}:|z|=1\}$. If we have an observable $g\in{\mathsf{span}}\{\varphi_i~|~i\in\mathbb N\}$ where $\varphi_i$ are the Koopman eigenfunctions, there exist corresponding Koopman modes $\wp_i\in\mathbb C$ of the observable $g$, then we have the following \emph{Koopman mode decomposition} \citep{mezic2005spectral}:
\begin{align*}
    (Ug)(x_t)=\sum_{i\in\mathbb N}\xi_i^t\wp_i\varphi_i(x_0).
\end{align*}

The Koopman mode decomposition formula given above captures the governing features of the dynamics $\bm F$. In particular, it decomposes the expected dynamics $\bm F$ observed by the observable $g$ into \emph{complex stationary modes} $\wp_i$, where the eigenvalues $\xi_i$ dictate the temporal measurements and the eigenfunctions $\varphi_i$ dictate the spatial measurements. 

The Koopman operator may not be a normal compact operator, and hence its eigenfunctions may fail to form a complete orthonormal basis of the space, thereby making the Koopman operator learning challenging. We therefore consider the time-lagged observable \emph{correlation} \citep{lasota2013chaos} defined as follows for the Koopman operator. The correlation in \eqref{eq_corr} can be used to define the notion of numerical radius. For a bounded linear operator $\mathscr T$ on a Hilbert space $\mathcal H$, its \emph{numerical radius} is \(\bm w(\mathscr T) \coloneqq  \sup_{f\in\mathcal H\setminus\{0\}}\dfrac{|\langle f,\mathscr Tf\rangle_{\mathcal H}|
}{\|f\|_{\mathcal H}^{2}}.\)

\begin{definition}[Correlation]
    For an observable $f:\Omega\to\mathbb{C}$ such that \(f\in L^2(\mu)\), the time-\(t\) correlation with itself is
\begin{align}\label{eq_corr}
    C_f(t)\coloneqq\langle f,U^t f\rangle_\mu = 
    \mathbb{E}_{x_0\sim\mu}
\left[\overline{f(x_0)}f(x_t)\right],
\qquad
x_t=\bm F^t(x_0)
\end{align} 
where \(U^tf=f\circ\bm F^t\) and $\bm F^t$ is the $t-$fold composition of $\bm F$ with itself where $\bm F^1\equiv\bm F$. Whenever $U^t$ is bounded, \(\bm w(U^t) = \sup_{f\ne0} \dfrac{|C_f(t)|}{C_f(0)}.\)
\end{definition}

\begin{definition}[Correlation-based Transient amplification]
Let $\mathscr T$ be a bounded linear operator on a Hilbert space $\mathcal H$. The finite-time correlation gain at time $t$ is $\Gamma_{\mathscr T}(t)\coloneqq\bm w(\mathscr T^t).$ We say that $\mathscr T$ exhibits correlation amplification at time $t$ if $\Gamma_{\mathscr T}(t)>1$. If the spectral radius of $\mathscr T$, $\rho(\mathscr T)<1$, then this is called \emph{correlation based transient amplification}.
\end{definition}

\subsection{Kernelized Representation of the Koopman operator}\label{sub_sec_2.2}
Denote $\mathcal{X}\coloneqq\left\{x_i\right\}_{i=1}^M\subset\mathbb{R}^d$ where $M\in\mathbb N$, as distinct data points sampled through \eqref{eq_1} and let $\mathcal{Y}\coloneqq\left\{\bm F(x_i)\right\}_{i=1}^M\subset\mathbb{R}^d$. Let $k:\mathbb{R}^d\times\mathbb{R}^d\to\mathbb{R}$ be a continuous strictly positive definite symmetric kernel (denoted by $\succ0$). At some arbitrary vector $x\in\mathbb{R}^d$, define the canonical feature $\phi_z(x)=k(x,z)$. Then, the linear space given by $\mathsf{span}\{\phi_z:z\in\mathbb{R}^d\}$ extends by completion to a Hilbert space $\mathcal{H}_k$, called the \emph{reproducing kernel Hilbert space} (RKHS) generated by $k(\cdot,\cdot)$. For all functions $f\in\mathcal{H}_k$, the following properties hold true at $x\in\mathbb{R}^d$:
\begin{subequations}
\begin{align}
    \langle f,k(\cdot,x)\rangle_{\mathcal{H}_k}&=f(x)\label{eq_4a}\\
    \langle k(\cdot,y),k(\cdot,x)\rangle_{\mathcal{H}_k}&=k(x,y)\label{eq_4b}\\
    |f(x)|&\leq\|f\|_{\mathcal{H}_k}\cdot (k(x,x))^{\nicefrac{1}{2}}\label{eq_4c}.
\end{align}
\end{subequations}

The property shown in \eqref{eq_4a} is called the \emph{reproducing property} of $k(\cdot,x)$; when $f=k(\cdot,y)$ in \eqref{eq_4a}, we get \eqref{eq_4b} and finally \eqref{eq_4c} shows the boundedness of $f\in\mathcal{H}_k$ in $x\in\mathbb{R}^d$. In the setting of the RKHS $\mathcal H_k$, it is imperative to associate the domain of the Koopman operators as $\operatorname{dom}(U)\subseteq\mathcal{H}_k$ with $(Uf)(x)=f\circ\bm F(x)$ where $f\in\mathcal H_k$. With an additional assumption that the Koopman operator $U$ is \emph{densely defined} \citep{pedersen2012analysis} over $\mathcal H_k$, that is, $\overline{\operatorname{dom}(U)}=\mathcal H_k$, then one can have a well-defined \emph{adjoint} of the Koopman operator $U^*$ acting on the kernel sections $k_x\coloneqq k(\cdot,x)$; Lemma \ref{lem:koopman_kernel_adjoint} is the result that describes the same.

\begin{lemma}\label{lem:koopman_kernel_adjoint}
Consider the Koopman operator
\(U:\operatorname{dom}(U)\subseteq\mathcal H_k\to\mathcal H_k,~U f=f\circ\bm F\) where $\bm F$ is defined in \eqref{eq_1}. If $\overline{\operatorname{dom}(U)}=\mathcal H_k$, then $k_x\in\operatorname{dom}(U_F^*)$ and \({U^*k_x=k_{\bm F(x)}}\).
\end{lemma}

{KEDMD} provides a finite dimensional approximate surrogate for the Koopman operator \eqref{eq_Koopman} with the use of the kernels in their corresponding RKHS. Recall the sampled dataset $\mathcal{X}$ %that contains the distinct pairwise data points in $\mathbb{R}^d$ 
and define ${V}_\mathcal{X}\coloneqq\mathsf{span}\{k(\cdot,x_i):x_i\in\mathcal{X},~i=1,\ldots,M\}$. Consider an orthogonal projection $P_{\mathcal{X}}$ from $\mathcal{H}_k$ to $V_{\mathcal{X}}$, i.e. $P_\mathcal{X}f$ solves the regression problem: $\min_{g\in V_{\mathcal{X}}}\left\|f-g\right\|_{\mathcal{H}_k}.$ Then, \cite[Proposition 3.2]{doi:10.1137/24M1650120}, a finite dimensional KEDMD approximant of the Koopman operator $U$ in RKHS $\mathcal{H}_k$ is $\widehat{U}=P_{\mathcal{X}}U$ and the same is explicitly given as:
\begin{align*}
    \widehat{U}f=P_{\mathcal{X}}\left(Uf\right)=P_{\mathcal{X}}\left(f\circ\bm F\right)=
    \mathbf{G}_{\mathcal X}^{-1}\mathbf{A}_{\mathcal X},
\end{align*}
where the \emph{interaction matrix} $\mathbf{A}_{\mathcal X}\coloneqq\left[k(x_{i+1},x_j)\right]_{i,j=1}^M\in\mathbb{R}^{M\times M}$ and the \emph{kernel Gram matrix} $\mathbf{G}_{\mathcal X}\coloneqq\left[k(x_i,x_j)\right]_{i,j=1}^M\in\mathbb{R}^{M\times M}$. We also systematically incorporate the RKHS feature operator $\bm\Phi_{\mathcal X}:\mathbb R^M\to\mathcal H_k$ defined by $\bm\Phi_{\mathcal X}\coloneqq\begin{bmatrix}
    k_{x_1}&\cdots&k_{x_M}
\end{bmatrix}$ and therefore we get $\G_{\mathcal X}=\bm\Phi_{\mathcal X}^*\bm\Phi_{\mathcal X}$ and $\mathbf A_{\mathcal X}=\bm\Phi_{\mathcal Y}^*\bm\Phi_{\mathcal X}$. We provide the Tikhonov regularization to the Koopman surrogate $\widehat{U}f$ by considering regularizer $0<\lambda\ll1$ and let $\G_\lambda\coloneqq(\mathbf G_{\mathcal X}+\lambda I)$:
\begin{align}\label{eq_9}
    A_\lambda=(\mathbf G_{\mathcal X}+\lambda I)^{-1}\mathbf{A}_{\mathcal X}=\G_\lambda^{-1}\mathbf{A}_{\mathcal X}=(\bm\Phi_{\mathcal X}^*\bm\Phi_{\mathcal X}+\lambda I)^{-1}\left(\bm\Phi_{\mathcal Y}^*\bm\Phi_{\mathcal X}\right).%\in\mathbb{R}^{M\times M}.
\end{align}

\begin{figure}[t]
\centering

% ---------- LEFT: kernel table ----------
\begin{minipage}[c]{0.45\textwidth}
\centering
\footnotesize
\setlength{\tabcolsep}{3pt}
\renewcommand{\arraystretch}{1.35}

\textbf{Kernel Representations}\\[4pt]

\begin{tabular}{@{}l| l@{}}
\toprule
\textbf{Kernel} & \textbf{$k(x,z)$} \\
\midrule

Laplace
&
$\displaystyle \mathrm \exp({-\|x-z\|_1/\gamma})$
\\[3pt]

Mat\'ern-$3/2$
&
$\displaystyle \left(1+\frac{\sqrt{3}r}{\gamma}\right) \mathrm \exp{(-\sqrt{3}r/\gamma)}$
\\[3pt]

RQ
&
$\displaystyle
\left(1+\frac{r^2}{2\gamma^2}\right)^{-1}$
\\[3pt]

Gaussian RBF
&
$\displaystyle\mathrm {\exp}{\left(-r^2/(2\gamma^2)\right)}$
\\

\bottomrule
\end{tabular}

\vspace{3pt}

{\scriptsize
$r=\|x-z\|_2$, except that the Laplace kernel uses $\|x-z\|_1$, and $\gamma>0$ denotes the kernel scale.}

\end{minipage}
\hfill
% ---------- RIGHT: kernel geometry ----------
\begin{minipage}[c]{0.4\textwidth}
\centering
\includegraphics[
    width=\linewidth,
    trim=10 10 10 8,
    clip
]{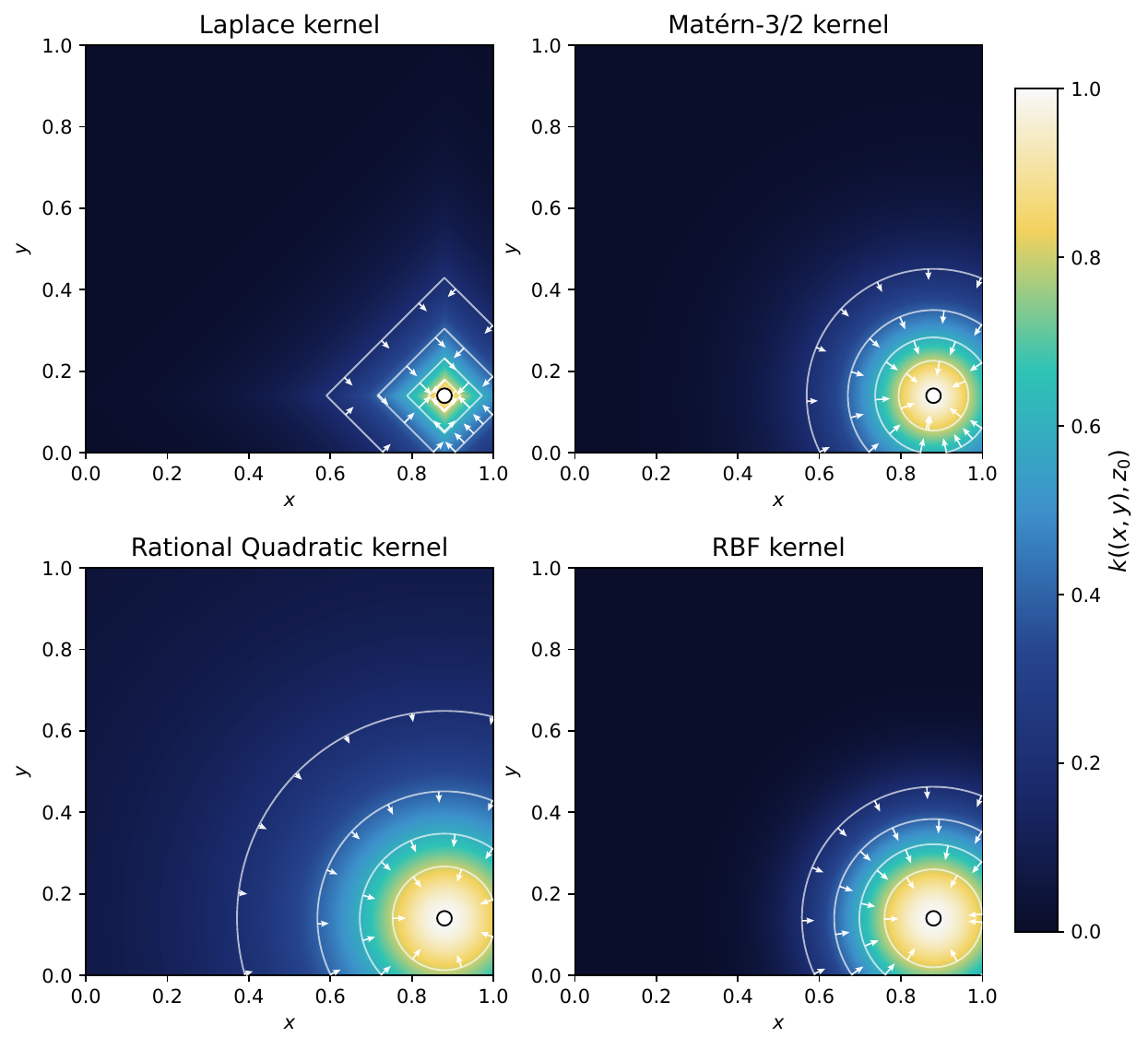}%{figs/kernel_geometry_gallery_1.pdf}
\end{minipage}
\caption{\textbf{Kernel representations and their induced local geometries.}
\textsc{Left:} analytic forms of the four kernels. \textsc{Right:} Representative kernel sections $k((x,y),z_0)$ on $[0,1]^2$ for $z_0=(0.88,0.14)$, illustrating the distinct norm geometries induced by the four kernels. White contours show equal-similarity level sets, while arrows indicate the local direction of increasing kernel similarity, $+\nabla_{(x,y)}k((x,y),z_0)$.}
\label{fig:kernel_geometry}
\end{figure}

\figureref{fig:kernel_geometry} tabulates the standard positive-definite real bounded kernels \citep{rasmussen2006gaussian} used in our study of kernel representation for neural dynamical systems. We also let $\G_{\mathcal Y}\coloneqq\left[k(\bm F(x_i),\bm F(x_j))\right]_{i,j=1}^M\in\mathbb{R}^{M\times M}$.

Let $V_{\mathcal Y}\coloneqq\mathsf{span}\{k_{\bm F(x_1)},\ldots,k_{\bm F(x_M)}\}$. The following Proposition \ref{prop:finite_transport} quantifies the deformation of the sampled kernel-induced geometry under the same physical dynamics $\bm F$ through the restriction of the adjoint of the Koopman operator $U$ from the Lemma \ref{lem:koopman_kernel_adjoint}. 

%[Finite transport of sampled kernel geometry]
\begin{proposition}\label{prop:finite_transport}
Define $T_{\bm F,\mathcal X}\coloneqq U^*\big|_{V_{\mathcal X}}$ by \(T_{\bm F,\mathcal X}:V_{\mathcal X}\to V_{\mathcal Y}\) by $T_{\bm F,\mathcal X}\!\left(\sum_{i=1}^M c_i k_{x_i}\right) = \sum_{i=1}^M c_i k_{\bm F(x_i)}$ where $\bm c\coloneqq\begin{bmatrix}
    c_1&\cdots&c_M
\end{bmatrix}$ is the coefficient vector. Then \(\left\|T_{\bm F,\mathcal X}\right\|_{\mathcal H_k\to\mathcal H_k}^{2} = \lambda_{\max}\left(\G_{\mathcal X}^{-1/2}\G_{\mathcal Y}\G_{\mathcal X}^{-1/2}\right)\), where $\lambda_{\max}(\bullet)$ is the maximum eigenvalue of $\bullet$. 
\end{proposition} 

The following definition measures the non-normality of a matrix $\mathscr A$ by quantifying the resolvent amplification outside the unit disk \citep{kreiss1962stabilitatsdefinition}, which will be used in our study in the latter part to investigate pseudospectral analysis of the KEDMD surrogates.
\begin{definition}
    The Kreiss constant of a matrix \(\mathscr A\) is 
\begin{align}
    \mathcal K(\mathscr A)\coloneqq\sup_{|z|>1}\left\{(|z|-1)\cdot\|(zI-\mathscr A)^{-1}\|\right\}.\label{eq_kreiss}
\end{align}
\end{definition}
%The Kreiss constant of a matrix \(\mathscr A\) quantifies the resolvent amplification outside the unit disk, thus measuring the potential for transient growth that is not visible from eigenvalues. 

\section{Transient Amplification and Pseudospectral Diagnostics}\label{sec:tran_amp}

% Preamble
%\usepackage{tikz}
%\usetikzlibrary{arrows.meta,positioning}

% ------------------------------------------------------------
% Main-text roadmap
% ------------------------------------------------------------
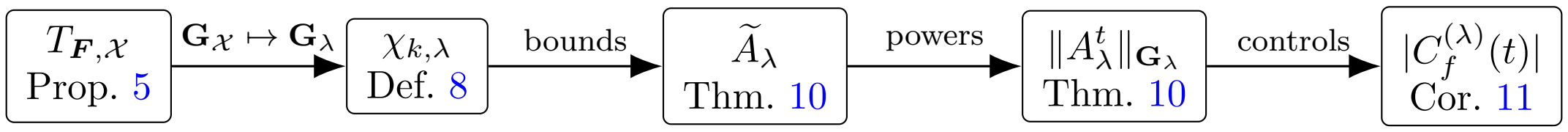
\begin{figure}[t]
\centering
\begin{tikzpicture}[
    node distance=15.75mm,
    >={Latex[length=2.9mm]},
    box/.style={
        draw,
        rounded corners=2pt,
        align=center,
        inner xsep=5pt,
        inner ysep=4pt,
        font=\small
    },
    arr/.style={
        ->,
        semithick
    }
]

\node[box] (T)
{
$\displaystyle T_{\bm F,\mathcal X}$\\[-0mm]
{%\scriptsize \S\ref{subsec:rkhs_transport},
Prop.~\ref{prop:finite_transport}}
};

\node[box, right=of T] (chi)
{
$\displaystyle \chi_{k,\lambda}$\\[-0mm]
{%\scriptsize \S\ref{subsec:regularized_transport},
Def.~\ref{def:regularized_transport}}
};

\node[box, right=of chi] (At)
{
$\displaystyle \widetilde A_\lambda$\\[-0mm]
{%\scriptsize \S\ref{subsec:regularized_transport},
Thm.~\ref{prpstn_8}}
};

\node[box, right=of At] (gain)
{
$\displaystyle \|A_\lambda^t\|_{\G_\lambda}$\\[-0mm]
{%\scriptsize \S\ref{subsec:regularized_transport},
Thm.~\ref{prpstn_8}}
};

\node[box, right=of gain] (corr)
{
$\displaystyle |C_f^{(\lambda)}(t)|$\\[-0mm]
{%\scriptsize \S\ref{subsec:finite_response},
Cor.~\ref{cor:observable_response}}
};

\draw[arr] (T) -- node[above, font=\scriptsize]
{$\G_{\mathcal X}\mapsto \G_\lambda$} (chi);

\draw[arr] (chi) -- node[above, font=\scriptsize]
{bounds} (At);

\draw[arr] (At) -- node[above, font=\scriptsize]
{powers} (gain);

\draw[arr] (gain) -- node[above, font=\scriptsize]
{controls} (corr);

\end{tikzpicture}

\caption{
Logical progression from finite kernel-section transport $T_{\bm F,\mathcal X}\coloneqq U^*\big|_{V_{\mathcal X}}$ to observable finite-time response $\displaystyle |C_f^{(\lambda)}(t)|$.}
\label{fig:theory_chain}
\end{figure}

In this section, we provide the theoretical outlook for the transient amplification and pseudospectral analysis that exist in the surrogate of the kernelized representation of the Koopman operator and are summarized in Figure \ref{fig:theory_chain}. Recall the KEDMD surrogate from \eqref{eq_9}.

\begin{definition}\label{dfn_III.I}
For a complex vector \(v\in\mathbb{C}^M\), define the \(\G_\lambda\)-geometry norm by $\left\|v\right\|_{\G_\lambda}^2 \coloneqq v^\ast \G_\lambda v,$ and the induced operator norm by \(\|A\|_{\G_\lambda} \coloneqq \sup_{v\neq0}\dfrac{\|Av\|_{\G_\lambda}}{\|v\|_{\G_\lambda}}.\)
\end{definition}

The following construction in Definition \ref{def:regularized_transport} separates three levels of kernel representation geometry. The kernel Gram matrix $\G_{\mathcal X}$ encodes the geometry of the sampled kernel sections before evolution, while $\G_{\mathcal Y}$ records that geometry after the same physical map $\bm F$ is applied. Their relative deformation is measured by finite kernel-section transport, and its regularized form $\chi_{k,\lambda}(\bm F;\mathcal X)$ enters the normalized KEDMD surrogate. 

\begin{definition}\label{def:regularized_transport}
%For $\G_\lambda=\G_{\mathcal X}+\lambda I\succ0$, 
Define regularized transport as 
\(\chi_{k,\lambda}(\bm F;\mathcal X)\coloneqq \left\| \G_\lambda^{-1/2} \G_{\mathcal Y} \G_\lambda^{-1/2} \right\|_2^{1/2}.\) Furthermore, $\chi_{k,0}(\bm F;\mathcal X)=\|T_{\bm F,\mathcal X}\|$.
\end{definition}

\begin{proposition}\label{prpstn_mech_bound}
Let the KEDMD correlation be defined as $C_f^{(\lambda)}(t) = v^\ast \G_\lambda A_\lambda^t v$. Then $|C_f^{(\lambda)}(t)| \leq \|v\|_{\G_\lambda}^2\,\|A_\lambda^t\|_{\G_\lambda}$ holds for $t\geq0$. If \(\left\|A_\lambda\right\|_{\G_\lambda}\geq 1\), then $|C_f^{(\lambda)}(t)| \leq\left\|v\right\|_{\G_\lambda}^2\,\left\|A_\lambda^t\right\|_{\G_\lambda}.$
\end{proposition}

The above proposition isolates three key ingredients that govern the correlation based transient amplification of the KEDMD surrogate, which are the observable coefficient size through the vector $v$, the induced growth of the operator through $\|A_{\lambda}\|_{\G_\lambda}$ and the kernel Gram conditioning. 

\begin{theorem}\label{prpstn_8}
Consider: $\widetilde A_\lambda \coloneqq \G_\lambda^{1/2}A_\lambda \G_\lambda^{-1/2} = \G_\lambda^{-1/2} \mathbf{A}_{\mathcal X} \G_\lambda^{-1/2},$ where \(A_\lambda = \G_\lambda^{-1}\mathbf{A}_{\mathcal X}\) and \(\G_\lambda\) is positive definite. Then, the following holds for every \(t\ge 0\),
\begin{enumerate}
\item $\|\tilde A_{\lambda}\|_2\leq\chi_{k,\lambda}(\bm F;\mathcal X)$.
    \item $\left\|A_\lambda^t\right\|_{\G_\lambda}=\left\|\widetilde A_\lambda^t\right\|_2$.
    \item $\left\|A_\lambda^t\right\|_{\G_\lambda} = \left\|\widetilde A_\lambda^t\right\|_2 \le\chi_{k,\lambda}(\bm F;\mathcal X)^t$.
    \item If \(\widetilde A_\lambda\) is normal, then $\left\|A_\lambda^t\right\|_{\G_\lambda} = \left\|\widetilde A_\lambda^t\right\|_2 = \left(\rho(\widetilde A_\lambda)\right)^t$, where $\rho(\widetilde A_\lambda)$ denotes the spectral radius of $\widetilde A_\lambda$. 
    \item If \(\sigma(\widetilde{A}_\lambda)\subseteq \{z:|z|\le 1\}\), then $\mathcal K(\widetilde A_\lambda)\le\; \sup_{t}\|A_\lambda^t\|_{\G_\lambda} \;\le\;\mathrm e\cdot n\cdot\mathcal K(\widetilde A_\lambda),$ where \(n\in\mathbb N\) is the KEDMD surrogate dimension. Furthermore, if $\sigma_\varepsilon(\widetilde A_\lambda)$ extends to $r_\varepsilon(\widetilde A_\lambda)$:
\begin{align}\label{eq_r9}
    r_\varepsilon(\widetilde A_\lambda) \coloneqq \sup\{|z|:z\in \sigma_\varepsilon(\widetilde A_\lambda)\}.
\end{align}
Then $\mathcal K(\widetilde A_\lambda)\ge {\varepsilon}^{-1}(r_\varepsilon(\widetilde A_\lambda)-1)$. Therefore, $\sup_{t\ge 0}\left\|A_\lambda^t\right\|_{\G_\lambda} \;\ge\; {\varepsilon}^{-1}({r_\varepsilon(\widetilde A_\lambda)-1}).$
\end{enumerate}
\end{theorem}
The key aspects of Theorem \ref{prpstn_8} establish that transient amplification in the KEDMD surrogate is fundamentally controlled by the non-normal geometry of the kernel-induced representation rather than by eigenvalues alone. The $\G_{\lambda}$-induced dynamics is exactly equivalent to the Euclidean dynamics of the normalized operator $\Tilde{A}_{\lambda}$. When this operator is normal, its spectral radius completely determines finite-time growth, whereas non-normality permits substantial transient amplification despite apparently stable eigenvalues. Lastly, the Kreiss and pseudospectral bounds provide a spectral analysis of this amplification, connecting outward pseudospectral expansion to unavoidable finite-time growth.

The following corollary identifies the observable-level consequence of the preceding operator theory in terms of the numerical radius of $\tilde A_{\lambda}$ and $\chi_{k,\lambda}(\bm F;\mathcal X)$. %After normalization by its initial $\G_{\lambda}$-norm geometry, every represented observable is controlled by the finite-time gain of the normalized KEDMD surrogate and, ultimately, by the regularized transport factor. %The estimate is an upper bound; it does not state that $\chi_{k,\lambda}(\bm F,\mathcal{X})>1$ produces amplification for every observable.

\begin{corollary}\label{cor:observable_response}
%Let $f$ be an observable represented in the regularized KEDMD surrogate by $v\in\mathbb C^M\setminus\{0\}$. 
Recall \(C_f^{(\lambda)}(t)\coloneqq v^*\G_\lambda A_\lambda^t v\) from Proposition \ref{prpstn_mech_bound} and $C_f^{\lambda}(0)=v^*\G_{\lambda}v=\left\|v\right\|_{\G_\lambda}^2$. Let $\bm w(\tilde A_{\lambda}^t)=\sup_{v\in\mathbb C^M\setminus\{0\}}\dfrac{|C_f^{(\lambda)}(t)|}{C_f^{(\lambda)}(0)}$ be the numerical radius of $\tilde A_{\lambda}^t$. Then:
\[
%\frac{\left|C_f^{(\lambda)}(t)\right|}{C_{f}^{(\lambda)}(0)} 
\bm w(\tilde A_{\lambda}^t)
\le \left\|\tilde A_\lambda^t\right\|_2
=\left\|A_\lambda^t\right\|_{\G_\lambda} 
\le \chi_{k,\lambda}(\bm F;\mathcal X)^t.
\]
\end{corollary}

%\begin{proposition}[Transport control of the normalized KEDMD operator]\label{prop:transport_kedmd}
%Let
%\[
%A_X=\Phi_Y^*\Phi_X,
%\qquad
%A_\lambda=G_\lambda^{-1}A_X,
%\qquad
%\widetilde A_\lambda
%=
%G_\lambda^{1/2}A_\lambda G_\lambda^{-1/2}.
%\]
%Then
%\[
%\boxed{
%\|\widetilde A_\lambda\|_2
%\le
%\chi_{k,\lambda}(F;X).
%}
%\]
%Consequently, for every integer $t\ge0$,
%\[
%\boxed{
%\|A_\lambda^t\|_{G_\lambda}
%=
%\|\widetilde A_\lambda^t\|_2
%\le
%\chi_{k,\lambda}(F;X)^t.
%}
%\]
%\end{proposition}

\section{Experiments}\label{sec:exp}
%In this section, we consider three important neural dynamical systems for the application of KEDMD that demonstrate the existence of transient amplification in the kernelized Koopman surrogates. We further provide the implication based on the pseudospectral analysis of the Koopman operator and Kreiss constants as well.

\subsection{Transient Amplification}
\figureref{fig:transient} shows the correlation based transient amplification of the neural dynamical system considered in \tableref{tab:neural_systems}. For the linear E--I benchmark, the exact physical propagator exhibits only moderate transient growth, with a peak amplification of $\sim1.68$. In contrast, the corresponding KEDMD surrogates exhibit markedly different growth in representation-space, ranging from $1.85$ for the Laplace kernel to $16.96$ for the RBF kernel. Since all surrogates are constructed from the same underlying snapshot pairs, this variation cannot be attributed to changes in the physical dynamics but instead reflects differences induced by the kernel representation. The same qualitative behavior persists for the nonlinear Wilson--Cowan and FitzHugh--Nagumo neural dynamics. In both cases, the local tangent response closely agrees with the finite-amplitude nonlinear perturbation response over the regime considered, while the learned Koopman surrogates exhibit substantially kernel-dependent transient growth. Wilson--Cowan (\figureref{fig:transient}(b)) produces peak representation-space amplifications of approximately $1.68$, $2.86$, $3.71$, and $4.71$, while FitzHugh--Nagumo (\figureref{fig:transient}(c)) produces $1.69$, $2.34$, $2.58$ and $3.44$ for Laplace, Mat\'ern-$3/2$, RQ, and Gaussian RBF kernels, respectively.

\begin{figure}[t]
\floatconts
  {fig:transient}
  {\caption{\textbf{Representation dependent transient amplification across neural dynamical systems.} Physical-state responses (\emph{left} within each pair) are compared with $\G_\lambda$-induced finite-time amplification of KEDMD surrogates (\emph{right}). In this figure and Table \ref{tab:neural_cross_system} included, $g_{\max}\coloneqq\max_n\|A_\lambda^n\|_{\G_\lambda}$ and $t^\star$ denotes the physical time at which $g_{\max}$ is attained. Different kernel representations of the same underlying dynamics exhibit markedly different transient growth, \emph{with a \textbf{consistent Laplace–Matérn32–RQ–Gaussian RBF} amplification hierarchy}.}}
  {%
    %\frame
    {\subfigure[Linear E-I]{\label{fig:E-I_transient}%
      \includegraphics[width=.76\linewidth]{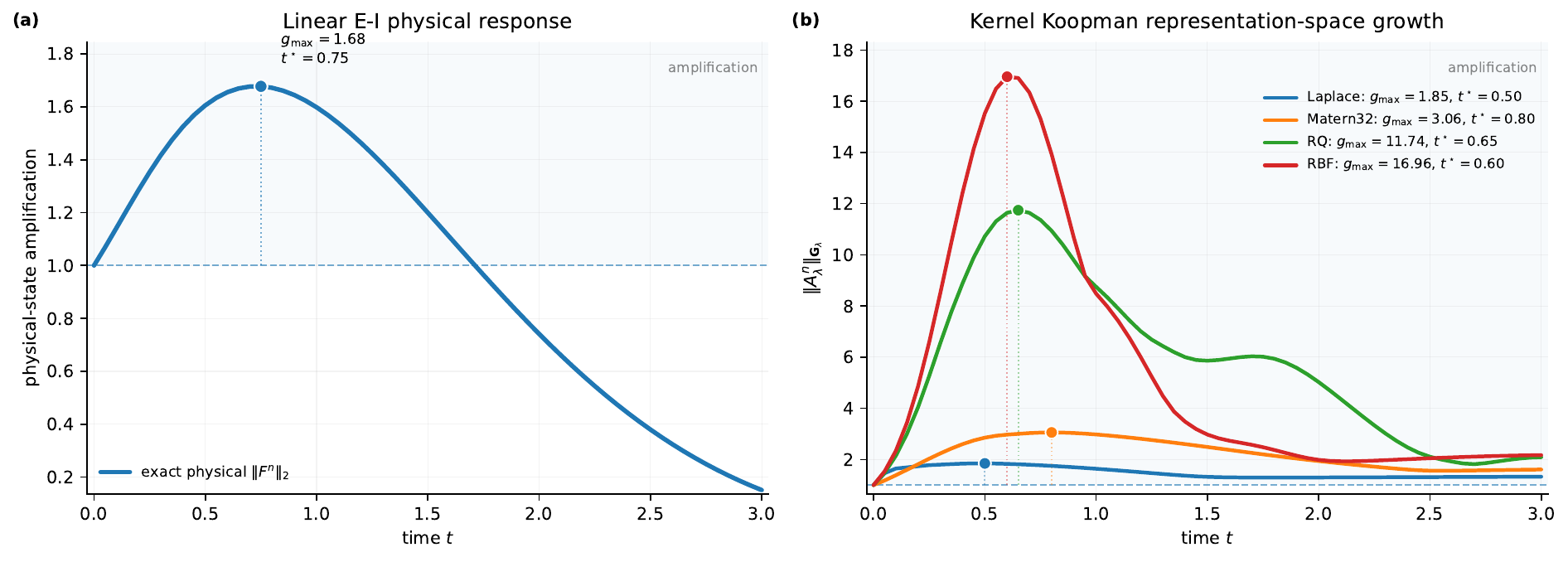}}}%
    \qquad
    %\frame
    {\subfigure[Wilson-Cowan]{\label{fig:W-C_transient}%
      \includegraphics[width=0.76\linewidth]{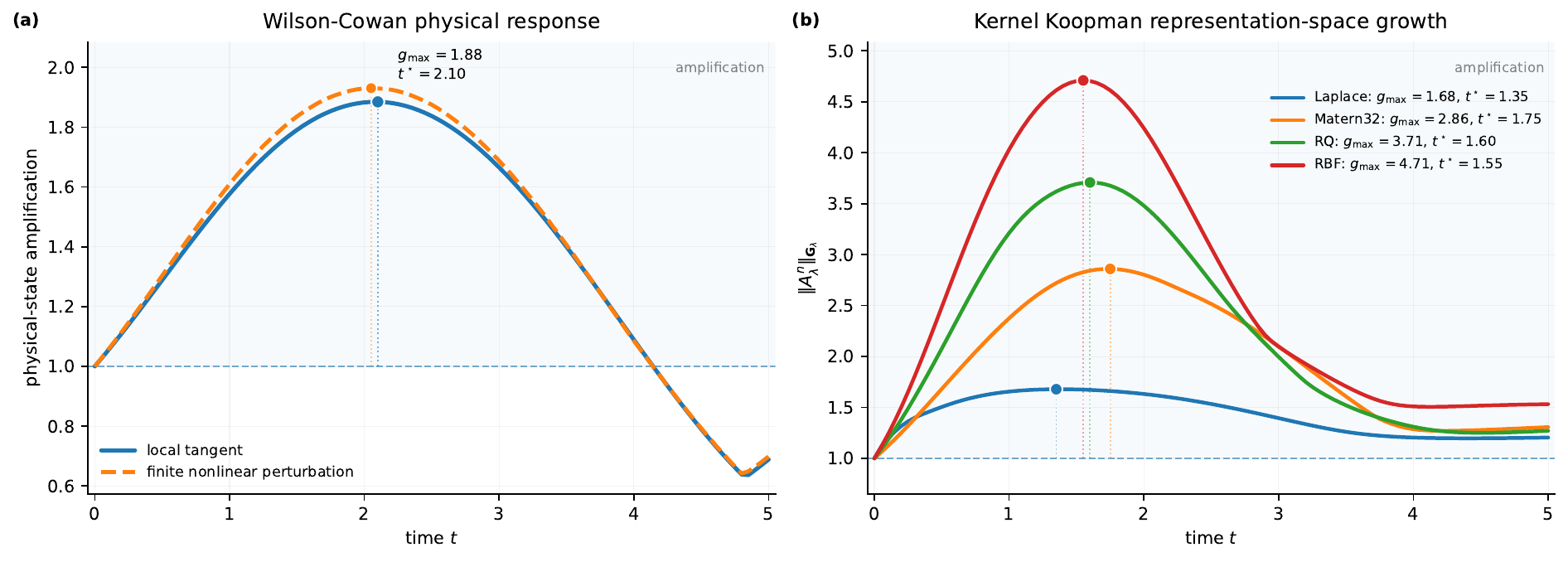}}}
    \qquad
    %\frame
    {\subfigure[FitzHugh-Nagumo]{\label{fig:F-N_transient}%
      \includegraphics[width=0.76\linewidth]{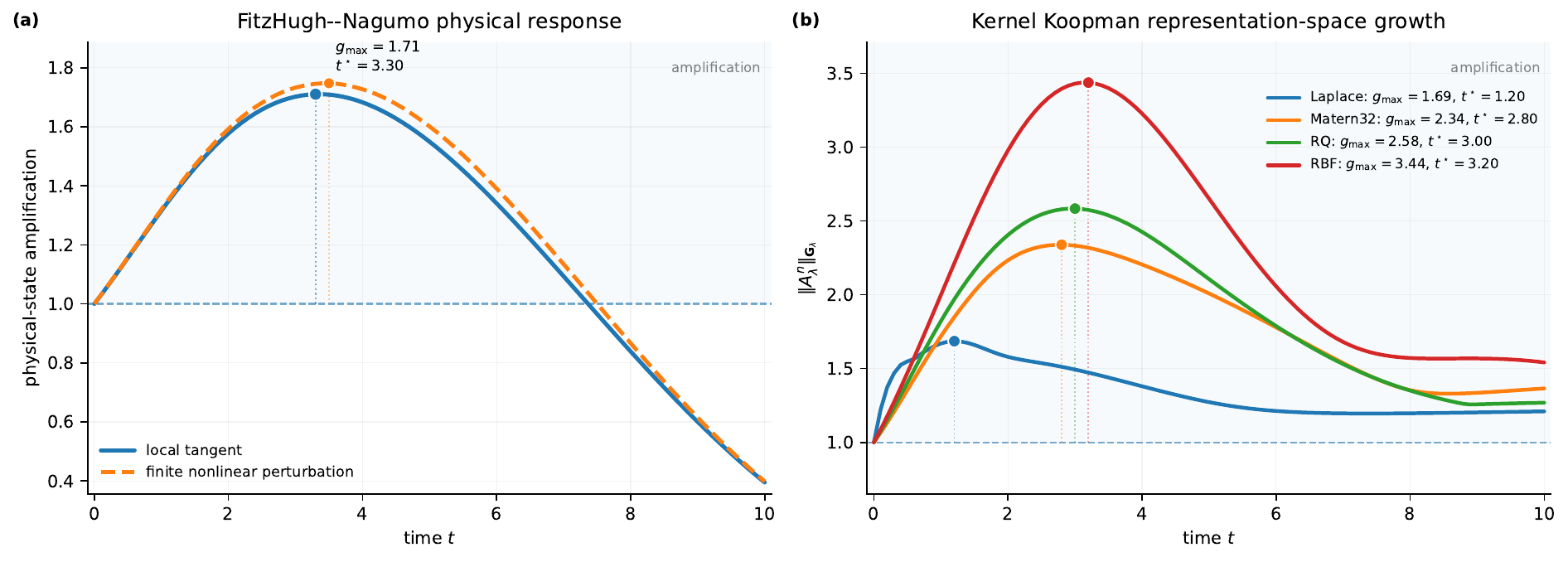}}}
  }
\end{figure}

\subsection{Pseudospectral and Kreiss Diagnostics}
The kernel representation-dependent transient growth in Figure~\ref{fig:transient} is accompanied by the corresponding changes in the resolvent geometry of the normalized KEDMD surrogates. Although their spectral radii remain close to unity, the pseudospectra differ systematically across kernel representations, revealing finite-time sensitivity that is not apparent from eigenvalues alone. Complete pseudospectral maps for all kernel--system combinations (total \emph{{12}} combinations) are provided in \figureref{fig:pseudo_sepctra} in Appendix \ref{app:pseudospectra}. We summarize this resolvent sensitivity using the Kreiss estimate based on grids $\widehat{\mathcal K}$ in Table \ref{tab:neural_cross_system}. The separation is noticeable for the linear E--I benchmark, where $\widehat{\mathcal K}$ increases from $1.371$ for the Laplace to $5.773$ for the Gaussian RBF. Thus, while the underlying neural system determines the magnitude of the resolvent response, the kernel representation consistently determines its ordering. 

\begin{table*}[h]
%\scriptsize
\centering
\caption{\textbf{Representation-dependent finite-time and pseudospectral diagnostics across the three neural dynamical systems.} Here, $\widehat{\mathcal K}$ is the grid-based discrete Kreiss estimate, and $r_{10^{-2}}$ is the radial extent of the $10^{-2}$-pseudospectrum.}
\label{tab:neural_cross_system}
\small
\begin{tabular}{llccccc}
\toprule
\textbf{Neural Dynamical System}
&
\textbf{Kernel}
&
$\boldsymbol{\rho(\widetilde A_\lambda)}$
&
$\boldsymbol{g_{\max}}$
&
$\boldsymbol{t_\star}$
&
$\boldsymbol{\widehat{\mathcal K}}$
&
$\boldsymbol{r_{10^{-2}}}$
\\
\midrule

\multirow{4}{*}{Linear E--I}
& Laplace
& 1.0000 & 1.847 & 0.50 & 1.370 & 0.997 \\
& Mat\'ern-$3/2$
& 1.0000 & 3.058 & 0.80 & 1.676 & 1.000 \\
& RQ
& 1.0000 & 11.742 & 0.65 & 4.261 & 1.014 \\
& RBF
& 1.0000 & \textbf{16.959} & 0.60 & \textbf{5.773} & 1.044 \\
\midrule

\multirow{4}{*}{Wilson--Cowan}
& Laplace
& 0.9999 & 1.679 & 1.35 & 1.251 & 0.998 \\
& Mat\'ern-$3/2$
& 1.0000 & 2.860 & 1.75 & 1.372 & 1.000 \\
& RQ
& 1.0000 & 3.708 & 1.60 & 1.658 & 1.000 \\
& RBF
& 1.0001 & \textbf{4.710} & 1.55 & \textbf{2.091} & 1.000 \\
\midrule

\multirow{4}{*}{FitzHugh--Nagumo}
& Laplace
& 1.0000 & 1.686 & 1.20 & 1.200 & 0.997 \\
& Mat\'ern-$3/2$
& 1.0004 & 2.339 & 2.80 & 1.391 & 0.998 \\
& RQ
& 1.0003 & 2.584 & 3.00 & 1.486 & 0.998 \\
& RBF
& 1.0006 & \textbf{3.437} & 3.20 & \textbf{1.796} & 0.998 \\
\bottomrule
\end{tabular}
\end{table*}

\section{Conclusion}
We studied the kernelized Koopman representations for the neural dynamical systems where we demonstrate that a learned Koopman surrogate is not determined by the underlying neural flow and snapshot data alone, rather the RKHS in which that dynamics is represented, is itself a consequential part of the finite-time dynamics of the surrogate. This distinction is invisible if the learned Koopman operator is studied only by its spectrum. Across stable E--I, Wilson--Cowan, and FitzHugh--Nagumo dynamics, we found that different kernel representations of the same snapshot evolution produce substantially different finite-time operator growth and Koopman resolvent geometry. With the standard choices of four kernels, we observe a consistent kernel hierarchy (see \figureref{fig:transient}) in the realized transient and Kreiss diagnostics (see Table \ref{tab:neural_cross_system}). 

Our research work also has certain limitations. In particular, our work quantifies the kernel representation geometry induced on sampled RKHSs sections and on their regularized KEDMD surrogates; however, our research does not yet completely characterize the Koopman composition operator on the respective RKHSs. Furthermore,  $\chi_{k,\lambda}$ provides a one-step geometric control rather than a sharp characterization of multi-step transient growth; the latter also depends on the nonnormal representation of the normalized surrogate. 

Our prospective future directions include extending the investigation of transient amplification phenomena in complex neural dynamical systems. Taking inspiration from \citep{gonzalez2024the}, it is also important to investigate for a given neural flow, when the Koopman operators are densely defined, closable, bounded, or necessarily unbounded, and to determine how these infinite-dimensional properties are reflected in the finite transport operators $T_{\bm F,\mathcal X}$. Understanding this operator theoretic relation would provide a principled route from sampled RKHS geometry to intrinsic properties of the Koopman operator itself.

%\acks{Acknowledgements go here.}

\bibliography{NeurReps_2026_Template/ref}

\appendix

\section{Neural Dynamical Systems}\label{sec:neur_dyn}

\subsection{Linearized Excitatory--Inhibitory Dynamics}
We first consider a stable linearized excitatory--inhibitory (E--I) population model,
\begin{equation*}
    \dot{\mathbf{x}}(t)
    =
    J\mathbf{x}(t),
    \qquad
    \mathbf{x}(t)
    =
    \begin{bmatrix}
        \delta E(t)\\
        \delta I(t)
    \end{bmatrix},
    %\label{eq:linear_EI}
\end{equation*}
where $\delta E$ and $\delta I$ denote deviations of the excitatory and inhibitory population activities from equilibrium. We use
\begin{equation*}
    J
    =
    \begin{bmatrix}
        0.8 & -4.0\\
        1.0 & -2.8
    \end{bmatrix}\in\mathbb R^{2\times 2}.
    %\label{eq:EI_J}
\end{equation*}
For a sampling interval $\Delta t$, the exact discrete-time flow is
\begin{equation*}
    \mathbf{x}_{n+1}
    =
    F_{\Delta t}\mathbf{x}_n,
    \qquad
    F_{\Delta t}
    =
    \exp(J\Delta t),
    %\label{eq:EI_discrete}
\end{equation*}
with $\Delta t=0.05$ in our experiments.

\subsection{Wilson--Cowan Population Dynamics}
%To examine nonlinear excitatory--inhibitory population dynamics, 
We consider the Wilson--Cowan system from \citep{wilson1972excitatory}:
\begin{align*}
    \tau_E \dot{E}
    &=
    -E
    +(1-rE)
    S\!\left(
        w_{EE}E-w_{EI}I+P
    \right),
    \label{eq:WC_E}\\
    \tau_I \dot{I}
    &=
    -I
    +(1-rI)
    S\!\left(
        w_{IE}E-w_{II}I+Q
    \right),
    %\label{eq:WC_I}
\end{align*}
where $E(t)$ and $I(t)$ denote the excitatory and inhibitory population activities, respectively. The nonlinear activation is given by the sigmoidal function as  follows:
\begin{equation*}
    S(u)
    =
    \frac{1}
    {1+\exp[-a(u-\theta)]}.
    %\label{eq:WC_sigmoid}
\end{equation*}
The following catalogue of parameters were employed in the respective simulation:
\begin{equation*}
\begin{aligned}
    \tau_E &= 1.0,
    &\tau_I &= 2.4,
    &w_{EE} &= 12.0,
    &w_{EI} &= 8.0,\\
    w_{IE} &= 10.0,
    &w_{II} &= 1.7,
    &P &= -1.7,
    &Q &= -2.6,\\
    a &= 0.92,
    &\theta &= 0,
    &r &= 1.0 .
\end{aligned}
%\label{eq:WC_parameters}
\end{equation*}

\subsection{FitzHugh--Nagumo Excitable Dynamics}
We consider the FitzHugh--Nagumo model \citep{fitzhugh1961impulses,nagumo1962active}
\begin{align*}
    \dot{v}
    &=
    v-\frac{v^3}{3}-w+I_{\mathrm{ext}},
    %\label{eq:FHN_v}
    \\
    \dot{w}
    &=
    \varepsilon
    \left(
        v+a-bw
    \right),
    %\label{eq:FHN_w}
\end{align*}
where $v(t)$ represents the fast voltage-like variable and $w(t)$
is the slow recovery variable. We use the stable excitable regime with parameters $a=0.7,~
    b=0.8,
    ~
    \varepsilon=0.08,
    ~
    I_{\mathrm{ext}}=0.10.$

\section{Proofs}\label{apd:first}

\subsection{Proof for Lemma \ref{lem:koopman_kernel_adjoint}}

\begin{proof}
For any $f\in\operatorname{dom}(U)\subseteq\mathcal H_k$, the reproducing property gives
\begin{align*}
\langle U f,k_x\rangle_{\mathcal H_k} &= (Uf)(x) = f(\bm F(x)) = \langle f,k_{\bm F(x)}\rangle_{\mathcal H_k}\\
\implies \left|\langle U f,k_x\rangle_{\mathcal H_k}\right|& = \left| \langle f,k_{\bm F(x)}\rangle_{\mathcal H_k}\right|\le\|f\|_{\mathcal H_k}\,\|k_{\bm F(x)}\|_{\mathcal H_k}.
\end{align*}
The second implication follows with the application of Cauchy–Bunyakovsky–Schwarz inequality. Thus, the functional $f\mapsto\langle Uf,k_x\rangle_{\mathcal H_k}$ is bounded with respect to the $\mathcal H_k$ norm on $\operatorname{dom}(U)$. Hence $k_x\in\operatorname{dom}(U^*)$. Since
$\operatorname{dom}(U)$ is dense in $\mathcal H_k$, the representing vector is unique and therefore $U^*k_x=k_{\bm F(x)}$. 
\end{proof}

\subsection{Proof for Proposition \ref{prop:finite_transport}}

\begin{proof}
For $h=\bm\Phi_{\mathcal X}\bm c=\sum_{i=1}^M c_i k_{x_i}\in V_{\mathcal X}$, the reproducing kernel Gram identities gives
\[
\left\|h\right\|_{\mathcal H_k}^2 = \left\|\bm\Phi_{\mathcal X}\bm c\right\|_{\mathcal H_k}^2 = \bm c^*\G_{\mathcal X}\bm c.
\]
By definition of $T_{\bm F,\mathcal X}$, $T_{\bm F,\mathcal X}h = \bm\Phi_{\mathcal Y}\bm c,$ and hence $\|T_{\bm F,\mathcal X}h\|_{\mathcal H_k}^2 = \bm c^*\G_{\mathcal Y}\bm c.$ Since $\G_{\mathcal X}\succ0$,
\[
\left\|T_{\bm F,\mathcal X}\right\|^2 = \sup_{\bm c\neq0} \frac{\bm c^*\G_{\mathcal Y}\bm c}{\bm c^*\G_{\mathcal X}\bm c}.
\]
Setting $b=\G_{\mathcal X}^{1/2}\bm c$ yields
\[\frac{\bm c^*\G_{\mathcal Y}\bm c}{\bm c^*\G_{\mathcal X}\bm c} = \frac{b^*\G_{\mathcal X}^{-1/2}\G_{\mathcal Y}\G_{\mathcal X}^{-1/2}b}{b^*b}.\]
Therefore, the Rayleigh--Ritz characterization gives
\(\left\|T_{\bm F,\mathcal X}\right\|^2 = \lambda_{\max} \!\left(\G_{\mathcal X}^{-1/2}\G_{\mathcal Y}\G_{\mathcal X}^{-1/2}\right).\)
\end{proof}

\subsection{Proof for Proposition \ref{prpstn_mech_bound}}
\begin{proof}
The first correlation bound follows from Cauchy–Bunyakovsky–Schwarz inequality in the \(\G_\lambda\) inner-product defined in \definitionref{dfn_III.I}, that is $|v^\ast \G_\lambda A_\lambda^t v| \leq \|v\|_{\G_\lambda}\,\|A_\lambda^t v\|_{\G_\lambda} \leq \|v\|_{\G_\lambda}^2\,\|A_\lambda\|_{\G_\lambda}^t$. The operator-norm identity is obtained by rewriting the \(\G_\lambda\)-induced norm in Euclidean coordinates: 
\begin{align*}
    \left\|A_\lambda\right\|_{\G_\lambda} = &\sup_{v\neq 0} \frac{\left\|\G_\lambda^{1/2}A_\lambda v\right\|_2}{\left\|\G_\lambda^{1/2}v\right\|_2} \numberthis\label{eq_8}
    \\ 
= & \left\|\G_\lambda^{-1/2} \mathbf{A}_{\mathcal X} \G_\lambda^{-1/2}\right\|_2.
\end{align*}
Hence proved!
\end{proof}

\subsection{Proof for Theorem \ref{prpstn_8}}
\begin{proof}
\begin{enumerate}
\item Recall $\mathbf A_{\mathcal X}=\bm\Phi_{\mathcal Y}^*\bm\Phi_{\mathcal X}$, therefore
\(\widetilde A_\lambda = \G_\lambda^{-1/2}\bm\Phi_{\mathcal Y}^*\bm\Phi_{\mathcal X} \G_\lambda^{-1/2}\).
Hence,
\begin{align*}
    \widetilde A_\lambda &= \left(\bm\Phi_{\mathcal Y}\G_\lambda^{-1/2}\right)^* \left(\bm\Phi_{\mathcal{X}}\G_\lambda^{-1/2}\right),\\
    \implies\left\|\widetilde A_\lambda\right\|_2&\le\left\|\bm\Phi_{\mathcal Y}\G_\lambda^{-1/2}\right\|\cdot\left\|\bm\Phi_{\mathcal X}\G_\lambda^{-1/2}\right\|&&\text{(by submultiplicativity)}.
\end{align*}
Observe that
\begin{align*}
    \left\|\bm\Phi_{\mathcal Y}\G_\lambda^{-1/2}\right\|^2 &= \left\|\G_\lambda^{-1/2}\G_{\mathcal Y}\G_\lambda^{-1/2}\right\|_2 =\chi_{k,\lambda}^2(\bm F;\mathcal X),~\text{and}\\
    \left\|\bm\Phi_{\mathcal X}\G_\lambda^{-1/2}\right\|^2& =\left\|\G_\lambda^{-1/2}\G_{\mathcal X}\G_\lambda^{-1/2}\right\|_2.
\end{align*}
Since
\(0\preceq \G_{\mathcal X}\preceq \G_{\mathcal X}+\lambda I=\G_\lambda,\)
we have
\(\G_\lambda^{-1/2}\G_{\mathcal X}\G_\lambda^{-1/2}\preceq I\). Therefore, \(\|\bm\Phi_{\mathcal X}\G_\lambda^{-1/2}\|\le1.\) This immediately yields the desired result:
\(\left\|\widetilde A_\lambda\right\|_2\le\chi_{k,\lambda}(\bm F;\mathcal X).\)
\item Set \(y=\G_\lambda^{1/2}v\implies v=\G_\lambda^{-1/2}y\) in \eqref{eq_8}. Then $\|v\|_{\G_\lambda}^2=\left(\G_\lambda^{-1/2}y\right)^*\G_\lambda\left(\G_\lambda^{-1/2}y\right)=\|y\|_2^2$. Hence, 
\begin{align*}
    \left\|A_\lambda^t\right\|_{\G_\lambda} & = \sup_{y\neq0}\frac{\left\|A_\lambda^t\G_{\lambda}^{-1/2}y\right\|_{\G_\lambda}}{\left\|\G_{\lambda}^{-1/2}y\right\|_{\G_\lambda}}\\
    &= \sup_{y\neq 0}\frac{\left\|\G_\lambda^{1/2}A_\lambda^t \G_\lambda^{-1/2}y\right\|_2}{\left\|y\right\|_2}\\
    &=\|\widetilde A_\lambda^t\|_2.
\end{align*}
%Since $\G_\lambda^{1/2}A_\lambda^t \G_\lambda^{-1/2} = \left(\G_\lambda^{1/2}A_\lambda \G_\lambda^{-1/2}\right)^t = \widetilde A_\lambda^t.$ Therefore, $\|A_\lambda^t\|_{\G_\lambda} = \|\widetilde A_\lambda^t\|_2.$ 
\item Immediate consequence of previous two results.
\item Apply the spectral theorem on $\widetilde A_\lambda\in\mathbb R^{n\times n}$ to have $\widetilde A_\lambda = QDQ^*$ where \(Q\) is a unitary matrix and \(D=\operatorname{diag}(\mu_1,\cdots,\mu_n)\) is a diagonal matrix. Therefore, 
$$
\left\|\widetilde A_\lambda^t\right\|_2 = \left\|D^t\right\|_2 = \max_j |\mu_j|^t = \left(\rho(\widetilde A_\lambda)\right)^t\implies \|A_\lambda^t\|_{\G_\lambda} = \left(\rho(\widetilde A_\lambda)\right)^t.
$$

\item To prove this, we first recall the following result of the Kreiss matrix theorem \citep{trefethen2020spectra} for a square matrix $\mathscr A\in\mathbb C^{n\times n}$ and Euler's number $\mathrm e$: 
\begin{align}\label{eq_8r}
    \mathcal K(\mathscr A)\leq \sup_t\|\mathscr A^{t}\|\leq\mathrm e\cdot n\cdot\mathcal K(\mathscr A).
\end{align}
Let the assumption be true. %\(\sigma(\widetilde A_\lambda)\subseteq \{z:|z|\le 1\}\). 
Set $\mathcal M\coloneqq\sup_{t\ge 0}\|\widetilde A_\lambda^t\|_2.$ For any $z\in\mathbb C$ with \(|z|>1\), the Neumann series expansion of the resolvent gives $(zI-\widetilde A_\lambda)^{-1} = \sum_{t} z^{-t-1}\widetilde A_\lambda^t$ which further implies 
\begin{align*}
   \left\|(zI-\widetilde A_\lambda)^{-1}\right\|_2\le \sum_{t} |z|^{-t-1}\left\|\widetilde A_\lambda^t\right\|_2 \le%&\mathcal M\sum_{t}|z|^{-t-1}\\=&
\frac{\mathcal M}{|z|-1}.
\end{align*}
Taking $\sup$ over the region \(|z|>1\) yields $\mathcal K(\widetilde A_\lambda)\le\mathcal M.$ Since \(\mathcal M=\sup_{t\ge 0}\|A_\lambda^t\|_{\G_\lambda}\), we obtain $\mathcal K(\widetilde A_\lambda)\le \sup_{t\ge 0}\|A_\lambda^t\|_{\G_\lambda}.$ The extreme right side inequality up to a dimensional constant is the Kreiss matrix theorem $\sup_{t\ge 0}\|\widetilde A_\lambda^t\|_2 \le \mathrm e\,n\,\mathcal K(\widetilde A_\lambda)$ from \eqref{eq_8r}. Using \(\|A_\lambda^t\|_{\G_\lambda}=\|\widetilde A_\lambda^t\|_2\), this respective part settles. 

Finally, if \(z\in \sigma_\varepsilon(\widetilde A_\lambda)\) with \(|z|>1\), then by definition $\|(zI-\widetilde A_\lambda)^{-1}\|_2>\varepsilon^{-1}$. Hence, $(|z|-1)\,\|(zI-\widetilde A_\lambda)^{-1}\|_2 > \frac{|z|-1}{\varepsilon}.$ Take $\sup$ over all such \(z\) gives
\[
\mathcal K(\widetilde A_\lambda) \ge \frac{r_\varepsilon(\widetilde A_\lambda)-1}{\varepsilon},
\]
where $r_\varepsilon(\widetilde A_\lambda)$ defined in \eqref{eq_r9}. Combine the last inequality with $\mathcal K(\widetilde A_\lambda) \le \sup_{t\ge 0}\|A_\lambda^t\|_{\G_\lambda}$; hence proved!
\end{enumerate}
\end{proof}

\subsection{Proof for Corollary \ref{cor:observable_response}}
\begin{proof}
    First combine Proposition \ref{prpstn_mech_bound} and Theorem \ref{prpstn_8}(2,3) to have $\left|C_f^{(\lambda)}(t)\right|
\le
\|v\|_{\G_\lambda}^{\,2}
\left\|A_\lambda^t\right\|_{\G_\lambda}
=
\|v\|_{\G_\lambda}^{\,2}
\left\|\widetilde A_\lambda^t\right\|_2
\le
\|v\|_{\G_\lambda}^{\,2}
\chi_{k,\lambda}(\bm F;\mathcal X)^t.$ Then divide this inequality by $C_{f}^{(\lambda)}(0)=\|v\|_{\G_\lambda}^2$ to have the following inequality:
\[
\frac{\left|C_f^{(\lambda)}(t)\right|}{C_{f}^{(\lambda)}(0)} \le \left\|A_\lambda^t\right\|_{\G_\lambda} =
\left\|\tilde A_\lambda^t\right\|_2 \le \chi_{k,\lambda}(\bm F;\mathcal X)^t.
\]
Since $\frac{\left|C_f^{(\lambda)}(t)\right|}{C_{f}^{(\lambda)}(0)} \le \sup\frac{\left|C_f^{(\lambda)}(t)\right|}{C_{f}^{(\lambda)}(0)} =\bm w(\tilde A_{\lambda}^t)$. From the general theory of numerical ranges of bounded linear operators \citep{gustafson1997numerical}, we get $\bm w(\tilde A_{\lambda}^t)\leq\left\|\tilde A_{\lambda}^t\right\|_2$. The final proof follows after necessary ordering. 
\end{proof}
\section{Kernelized Regularization Sensitivity}\label{apd:second}
\begin{figure}[h]
    \centering
    \includegraphics[width=0.3\linewidth]{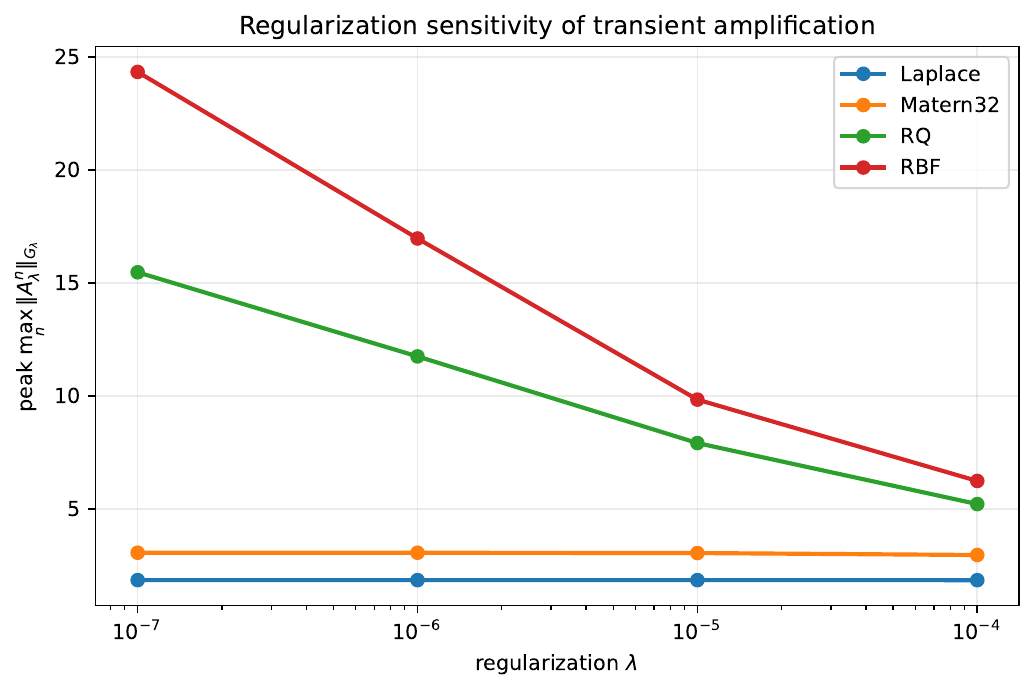}
    \hfill
    \includegraphics[width=0.3\linewidth]{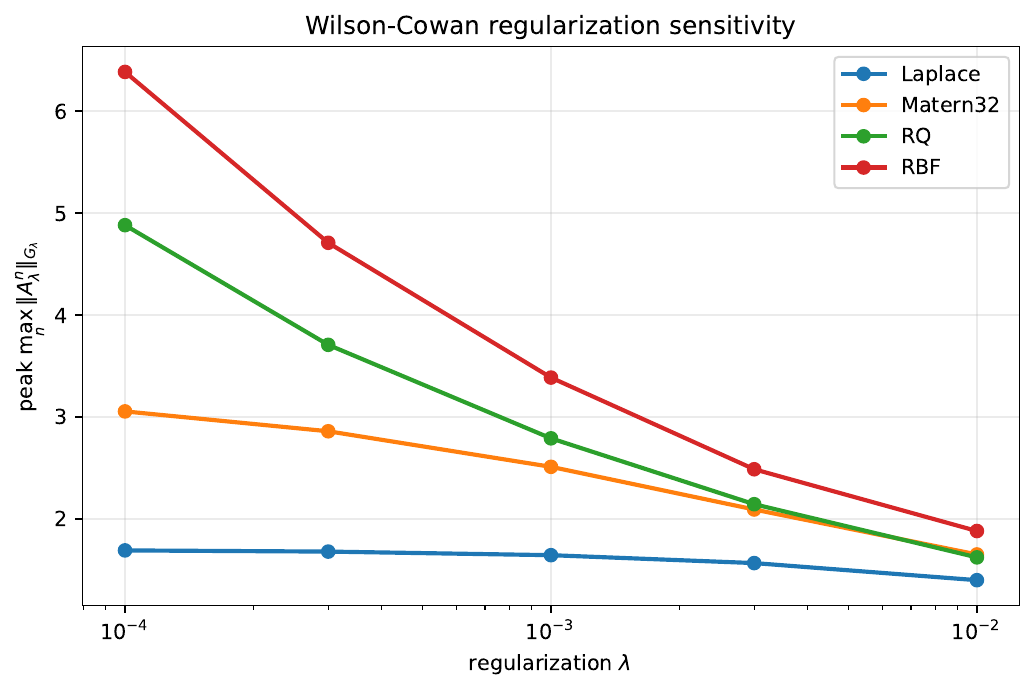}
    \hfill
    \includegraphics[width=0.3\linewidth]{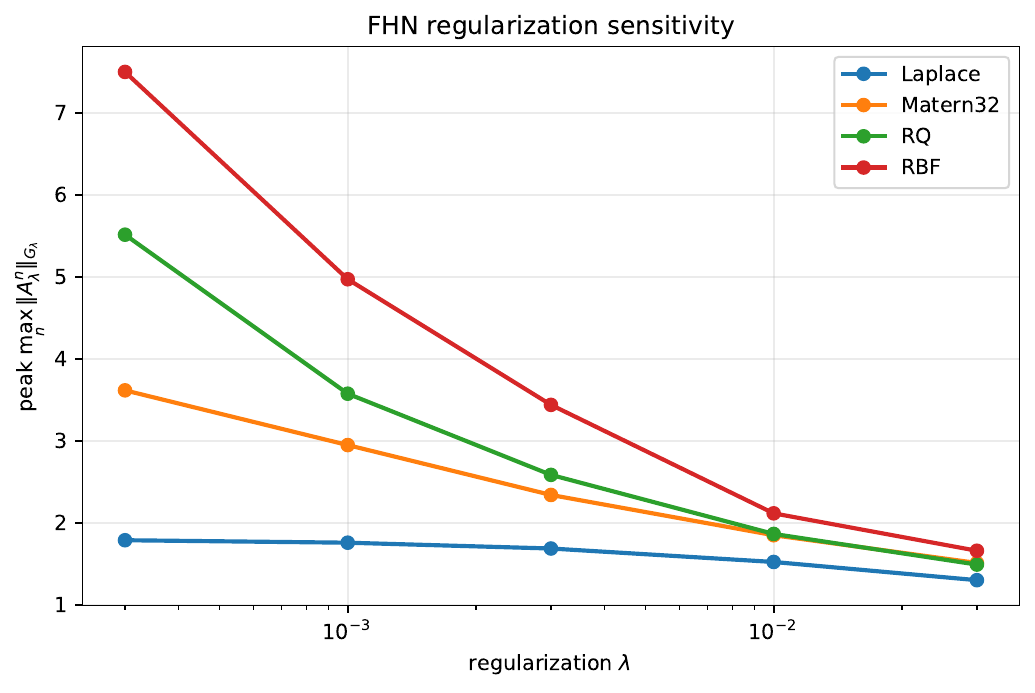}
    \caption{\textbf{Regularization sensitivity of representation-dependent transient amplification.} 
    Peak induced operator growth, $\max_n\|A_\lambda^n\|_{\G_\lambda}$, is shown as a function of the Tikhonov regularization parameter $\lambda$. 
    %Increasing regularization generally suppresses transient amplification, with the strongest dependence observed for the RBF and rational-quadratic representations and substantially weaker sensitivity for Laplace. %The contraction of the kernel-dependent separation at stronger regularization demonstrates that transient growth is governed jointly by the RKHS representation and the regularized Gram geometry.
    }
    \label{fig:reg_sens}
\end{figure}

\figureref{fig:reg_sens} shows that regularization acts as a systematic control on the transient response of the learned Koopman surrogates through KEDMD. Increasing $\lambda$ lifts the small eigenvalues of the kernel Gram matrix $\G_{\lambda}$ and reduces the sensitivity associated with the inverse Gram geometry. Consequently, the strongest transient growth is progressively suppressed as regularization increases. This effect is highly representation dependent as the Gaussian RBF and rational-quadratic surrogates exhibit the largest variation with $\lambda$, whereas the Laplace surrogate remains comparatively insensitive over the tested range and  Mat\'ern-$3/2$ exhibits intermediate behavior.

\section{Numerical Evaluation of the Kreiss constant} \label{app:kreiss}
For each kernel and neural dynamical system, we estimate the discrete Kreiss constant using the following procedure:

\begin{enumerate}
    \item Construct the regularized KEDMD operator
    \(
        A_\lambda
        =
        (\G_{\mathcal X}+\lambda I)^{-1}\mathbf A_{\mathcal X}.
    \)

    \item Form the geometry-normalized operator
    \(
        \widetilde A_\lambda
        =
        \G_\lambda^{1/2}
        A_\lambda
        \G_\lambda^{-1/2},
        ~
        \G_\lambda=\G_{\mathcal X}+\lambda I.
    \)

    \item Define a Cartesian (complex) grid $\mathcal G=\{x_i+\mathrm{i}y_j\}$ in the complex plane and retain points satisfying $|z|>1$.

    \item For every retained grid point, compute
    \(
        \sigma_{\min} (zI-\widetilde A_\lambda)
    \)
    and 
    \(
        R(z)
        =
        \dfrac{1}{
        \sigma_{\min}(zI-\widetilde A_\lambda)}.
    \)

    \item Evaluate
    \(
        K(z)
        =
        (|z|-1)R(z)
    \)
    and report
    \(
        \widehat{\mathcal K}
        =
        \max_{z\in\mathcal G,\;|z|>1}K(z).
    \)
\end{enumerate}
\begin{remark}
We highlight that $\widehat{\mathcal K}$ should not be interpreted as a direct prediction of the magnitude of the transient peak. Rather, it provides an independent resolvent-based diagnostic whose ordering tracks the independently computed finite-time amplification.    
\end{remark}

To test whether this hierarchy depends on the numerical complex grid, we repeated the calculation on nested $31^2$, $61^2$, and $121^2$ grids over the fixed domain $[-1.3,1.3]^2$. Refining from
$61^2$ to $121^2$ changes every estimate by at most approximately $1.1\%$, preserves the kernel ordering for all three systems, and places no maximizer on the outer computational boundary. The
observed hierarchy therefore reflects a stable feature of the learned resolvent geometry rather than a particular grid discretization.

\begin{table}[h]
\centering
\caption{
Grid-resolution sensitivity of the discrete Kreiss diagnostic. Each normalized KEDMD surrogate is held fixed while only the Cartesian complex-grid resolution is varied over the common domain $\Re(z),~\Im(z)\in[-1.3,1.3]$.}
\label{tab:kreiss_grid_convergence}
\small
\setlength{\tabcolsep}{4pt}
\begin{tabular}{llccc}
\toprule
\textbf{System}
&
\textbf{Kernel}
&
$\mathbf{31^2}$
&
$\mathbf{61^2}$
&
$\mathbf{121^2}$
\\
\midrule

Linear E--I
& Laplace
& 1.370 & 1.370 & 1.371 \\
& Mat\'ern-$3/2$
& 1.618 & 1.676 & 1.676 \\
& RQ
& 3.983 & 4.261 & 4.306 \\
& RBF
& 5.527 & 5.773 & 5.773 \\
\midrule

Wilson--Cowan
& Laplace
& 1.251 & 1.251 & 1.262 \\
& Mat\'ern-$3/2$
& 1.359 & 1.372 & 1.378 \\
& RQ
& 1.646 & 1.658 & 1.662 \\
& RBF
& 2.001 & 2.091 & 2.091 \\
\midrule

FitzHugh--Nagumo
& Laplace
& 1.200 & 1.200 & 1.200 \\
& Mat\'ern-$3/2$
& 1.391 & 1.391 & 1.398 \\
& RQ
& 1.486 & 1.486 & 1.489 \\
& RBF
& 1.796 & 1.796 & 1.796 \\
\bottomrule
\end{tabular}
\end{table}

\begin{figure}[h]
    \centering
    \includegraphics[width=0.3\linewidth]{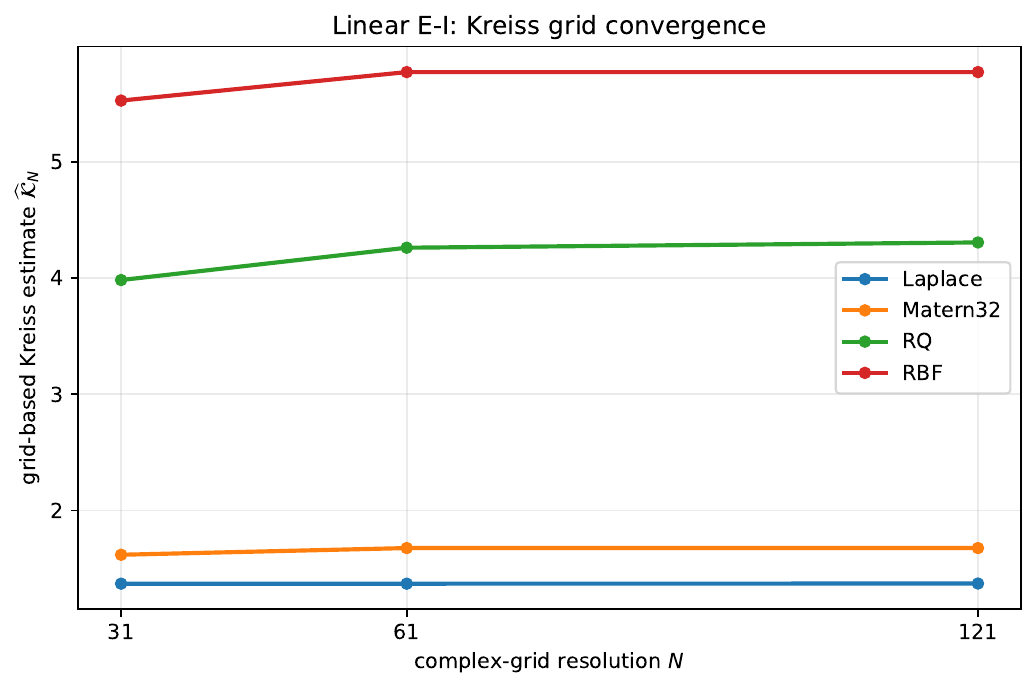}
    \hfill
    \includegraphics[width=0.3\linewidth]{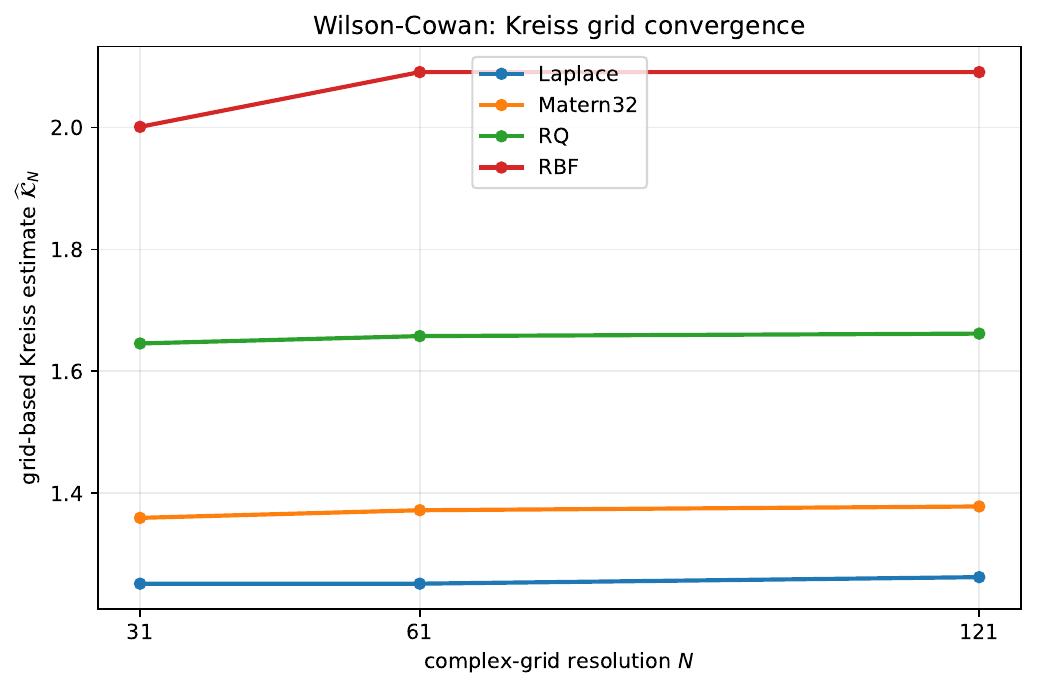}
    \hfill
    \includegraphics[width=0.3\linewidth]{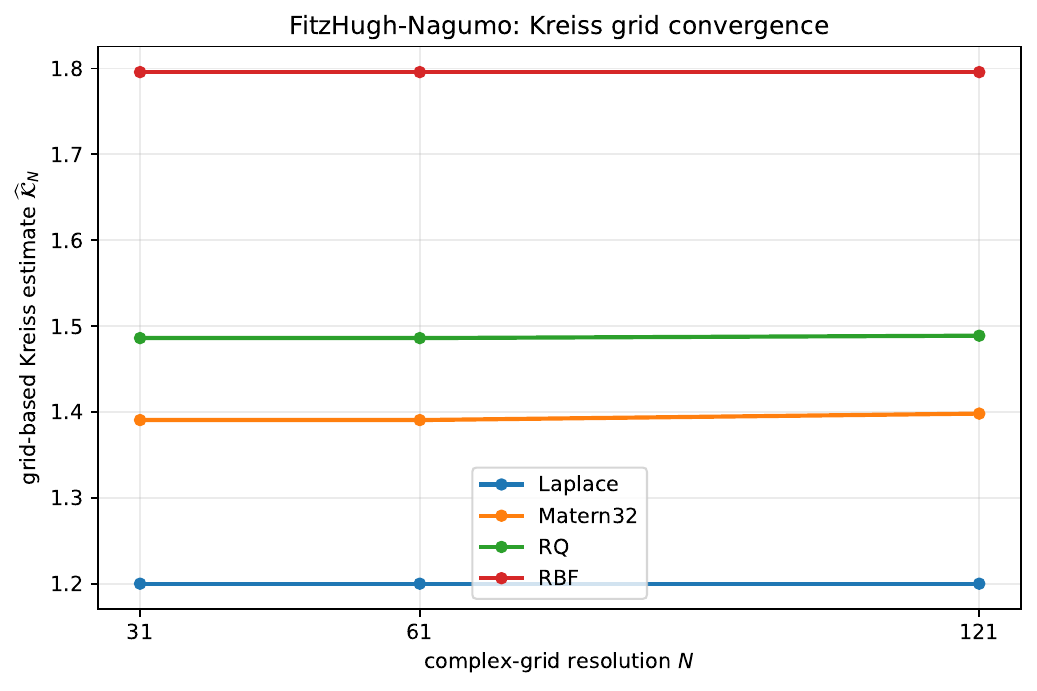}
    \caption{\textbf{Convergence of the grid-based Kreiss diagnostic under grid refinement.}
%The normalized KEDMD surrogate is held fixed for each kernel while the Cartesian resolvent grid is refined from $31^2$ to $61^2$ and $121^2$ over the common domain $[-1.3,1.3]^2$. Results are shown for the linear E--I (left), Wilson--Cowan (center), and FitzHugh--Nagumo (right) systems. The estimates stabilize as the grid is refined and preserve the Laplace--Mat\'ern-$3/2$--RQ--RBF ordering for every neural system. From $61^2$ to $121^2$, the largest relative change is approximately $1.1\%$, supporting the numerical robustness of the reported representation-dependent Kreiss hierarchy.
}
    \label{fig:Kreiss_grid_sens}
\end{figure}

\section{Pseudospectra for Neural Dynamical Systems}\label{app:pseudospectra}
%\begin{definition}
%    The \(\varepsilon\)-pseudospectrum of $\mathscr T$ denoted by $\sigma_\varepsilon(\mathscr T)$ is 
%    $$\sigma_\varepsilon(\mathscr T) \coloneqq \{z\in\mathbb C:\|(zI- \mathscr T)^{-1}\|>\varepsilon^{-1}\}.$$
%\end{definition}
\figureref{fig:pseudo_sepctra} reveals that the kernel-dependent transient amplification observed in \figureref{fig:transient} is accompanied by systematic changes in the resolvent geometry of the learned Koopman surrogates. Although normalized KEDMD operators have spectral radii close to unity, their pseudospectra differ substantially across representations. In particular, the high-resolvent regions become increasingly concentrated toward the positive-real portion of the unit-circle boundary when moving from Laplace to Mat\'ern-$3/2$, RQ, and RBF representations. The effect is strongest for the linear E--I benchmark, where the grid-based Kreiss estimate increases from $1.37$ for Laplace to $5.77$ for RBF, consistent with the corresponding increase in peak transient amplification from $1.85$ to $16.96$.

\begin{figure}[h]
\floatconts
  {fig:pseudo_sepctra}
  {\caption{\textbf{KEDMD surrogate pseudospectra of the Koopman operator for respective neural dynamical systems.} Color indicates the logarithm of the resolvent norm, $\log_{10}\left\|(zI-\widetilde A_\lambda)^{-1}\right\|_2$ where darker regions correspond to smaller resolvent amplification and therefore weaker sensitivity, whereas lighter regions indicate larger resolvent norms and stronger pseudospectral sensitivity.}
  }
  {%
    \subfigure[Linear E-I]{\label{fig:E-I_pseudo_sepctra}%
      \includegraphics[width=0.4\linewidth]{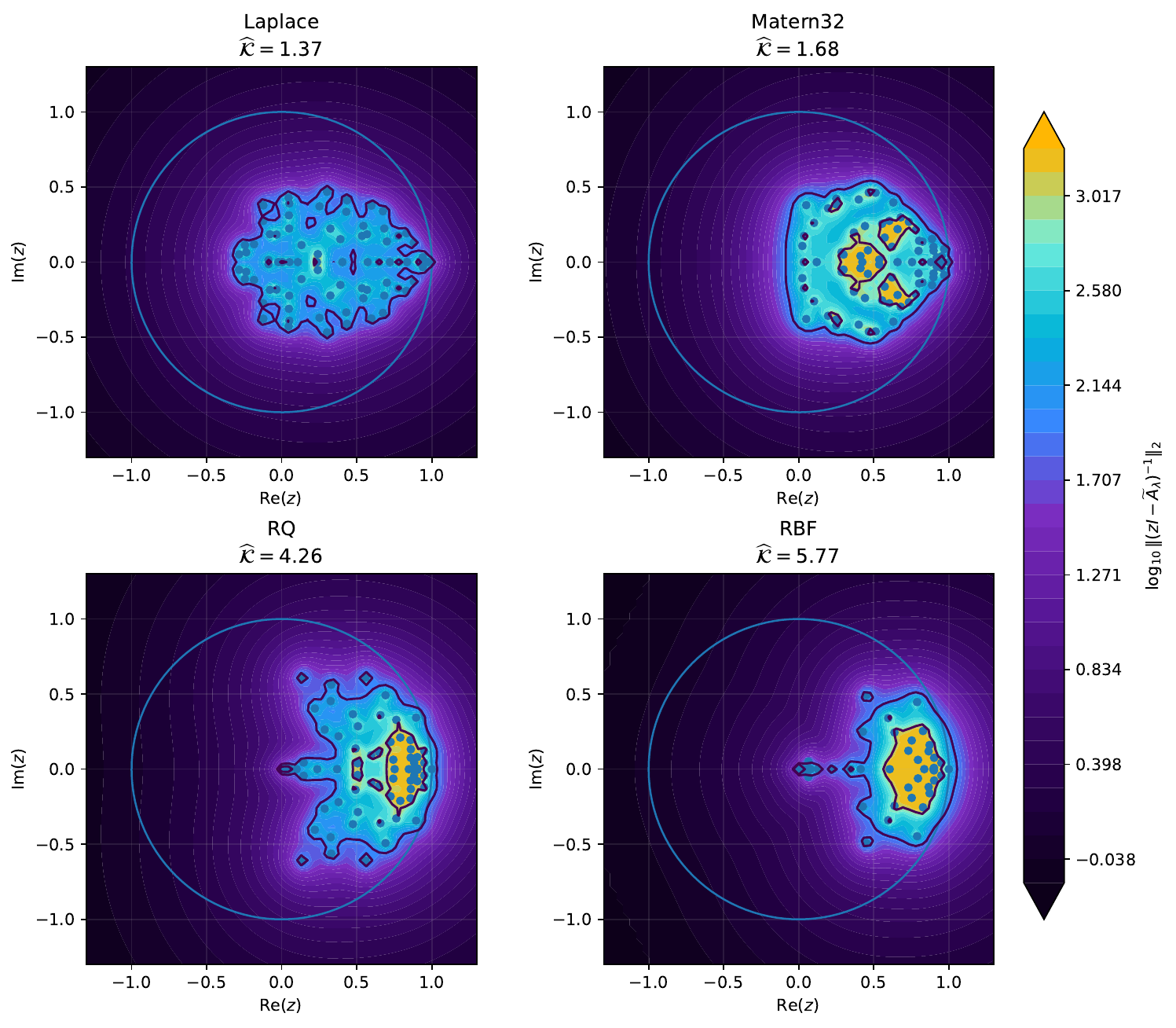}}%
    %\qquad
    \subfigure[Wilson-Cowan]{\label{fig:W-C_pseudo_sepctra}%
      \includegraphics[width=0.4\linewidth]{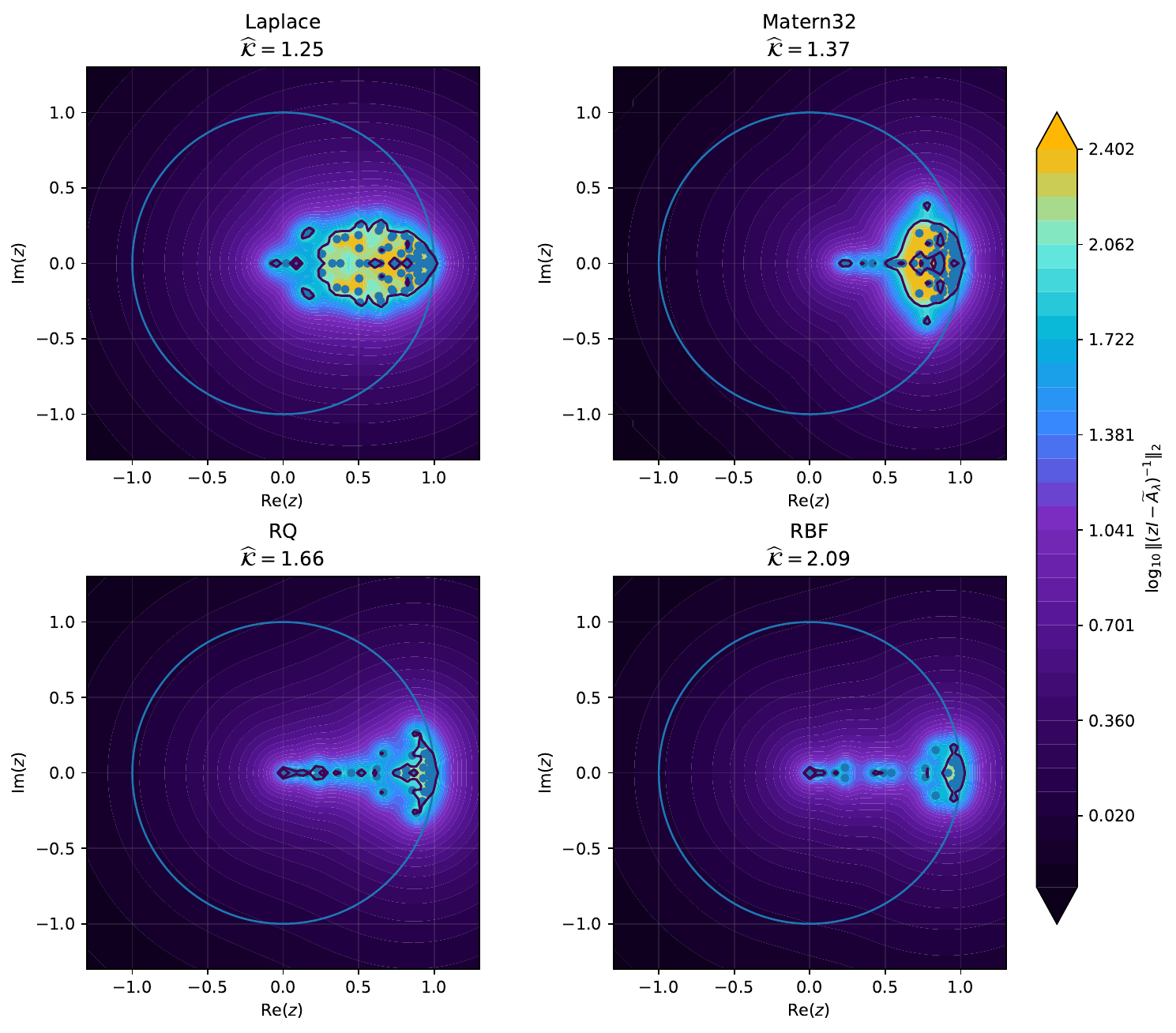}}
      %\qquad
    \subfigure[FitzHugh-Nagumo]{\label{fig:F-N_pseudo_sepctra}%
      \includegraphics[width=0.4\linewidth]{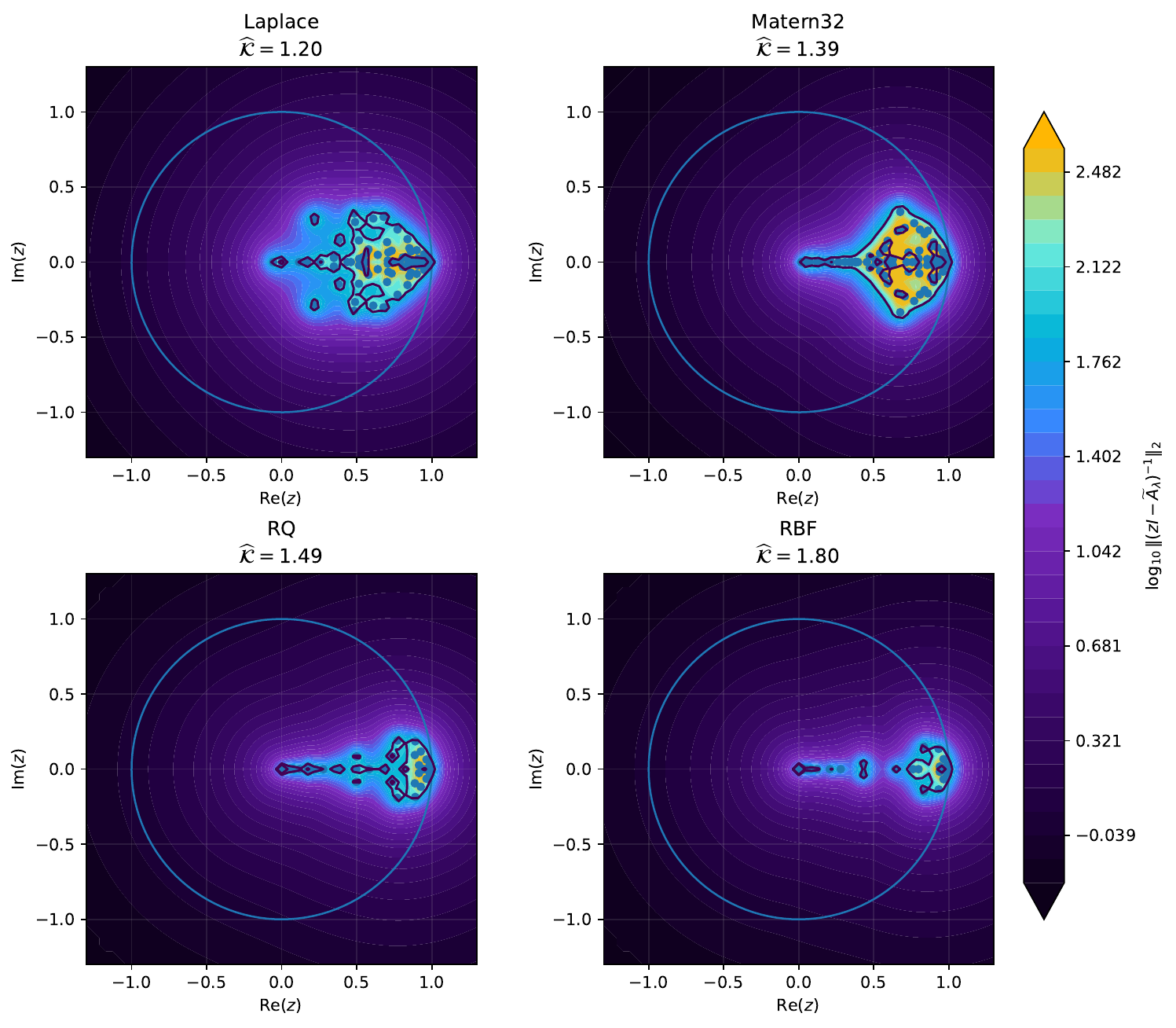}}
  }
\end{figure}

We note that the same qualitative ordering persists for the nonlinear Wilson--Cowan and FitzHugh--Nagumo systems. For Wilson--Cowan, $\widehat{\mathcal K}$ increases from $1.25$ to $2.09$, while for FitzHugh--Nagumo it increases from $1.20$ to $1.80$ between the Laplace and RBF representations. These system-dependent changes in resolvent sensitivity closely track the corresponding ordering of finite-time amplification.

\section{Mechanistic view of Kernel Representation of Neural Dynamics}\label{apd:mechanistic_WC_FHN}
\subsection{Observables used}
\tableref{tab:neural_observables} reports the continuous observable used for the mechanistic view of the kernel representation for the neural dynamical system considered in this paper. The notation $E_\star$ and $v_\star$ denotes the respective equilibrium points for the respective neural dynamical systems.
\begin{table}[h]
\centering
\caption{Observable functions used for the finite-time correlation analysis and Pareto-dominance experiments. %For each neural dynamical system, we select the first physically meaningful state coordinate relative to the corresponding stable equilibrium.
}
\label{tab:neural_observables}
\begin{tabular}{lll}
\hline
\textbf{Neural system} & \textbf{State vector} & \textbf{Observable $f$} \\
\hline
Stable linear E--I
& $x=(\delta E,\delta I)$
& $f(x)=\delta E$ \\

Wilson--Cowan
& $x=(E,I)$
& $f(x)=E-E_{\star}$ \\

FitzHugh--Nagumo
& $x=(v,w)$
& $f(x)=v-v_{\star}$ \\
\hline
\end{tabular}
\end{table}
\subsection{Mechanistic view}
The following definition is for the dominance depth count that we used to plot for the contours inside the mechanistic view of the KEDMD surrogate for the neural dynamical systems. 
\begin{definition}[Dominance-Depth Count]\label{dfn_dominance-depth-count}
Let $\{(x_i,y_i)\}_{i=1}^M$ be $M<\infty$ points in the Cartesian plane. The dominance depth count $D:\mathbb R\times \mathbb R\to\mathbb N$ is a function given as follows:
\begin{align*}
    D\left(\xi,\eta\right)\coloneqq\#\left\{m:x_m\leq\xi, y_m\leq\eta,(x_m,y_m)\neq(\xi,\eta)\right\}
\end{align*}
\end{definition}
In our experiment, $D\left(\xi,\eta\right)$ counts how many sampled kernel–regularization pairs dominate the point $\left(\xi,\eta\right)$ in the Pareto sense for a minimization problem.

\begin{sidewaysfigure}
    \centering
    \includegraphics[width=\linewidth]{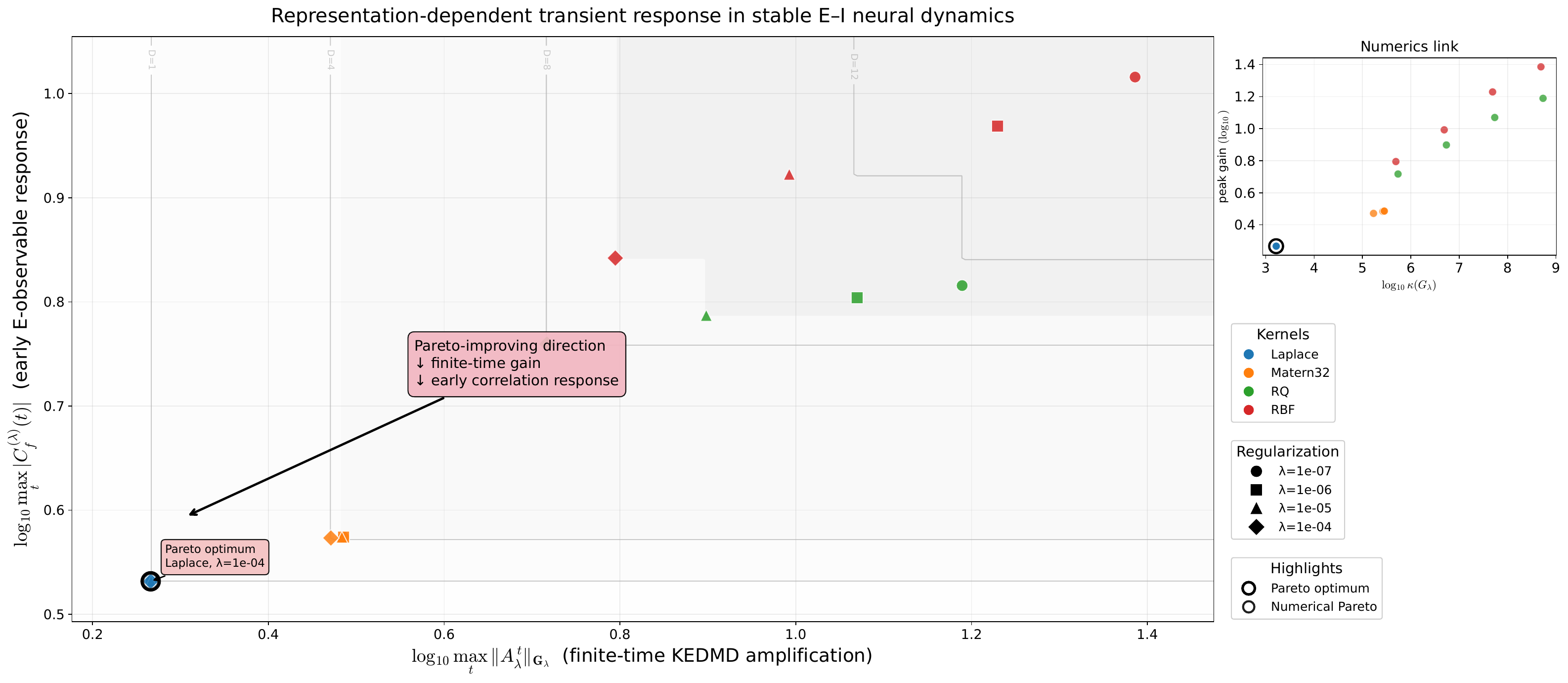}
    \caption{\textbf{Mechanistic perspective of KEDMD surrogates of the stable E--I.}}
    \label{fig:pareto_E-I}
\end{sidewaysfigure}

In \figureref{fig:pareto_E-I}, we provide a mechanistic perspective of kernel representation through a KEDMD surrogate for every choice of kernel considered on the stable E-I neural dynamical system; see \tableref{tab:neural_observables} for the used observable. In particular, each point corresponds to one kernel–regularization configuration and is evaluated in the two-objective plane defined by the peak KEDMD amplification and peak early-time observable correlation response, with lower values preferred along both axes. 

The resulting organization in \figureref{fig:pareto_E-I} is strongly representation dependent where Laplace configurations occupy the lower-left region, Matérn-3/2 appears at intermediate levels, while RQ and especially RBF shift progressively toward larger transient gain and stronger observable response. The dominance-depth contours (see Definition \ref{dfn_dominance-depth-count} in Appendix \ref{apd:mechanistic_WC_FHN}) quantify this ordering by indicating how many sampled configurations simultaneously outperform a given location in both objectives; therefore, increasing contour level toward the upper-right represents progressively more strongly dominated behavior rather than a probability density. In this experimental sweep, the Laplace kernel representation at regularization $\lambda=10^{-4}$ emerges as the empirical Pareto optimum, indicating that it provides the most favorable joint balance of finite-time operator growth and early observable response among the tested configurations. The accompanying inset further links this behavior to the conditioning of the regularized kernel Gram matrix, showing that the configurations with larger transient amplification are also associated with poorer kernel-induced numerical geometry. 

\begin{sidewaysfigure}
    \centering
    \includegraphics[width=\linewidth]{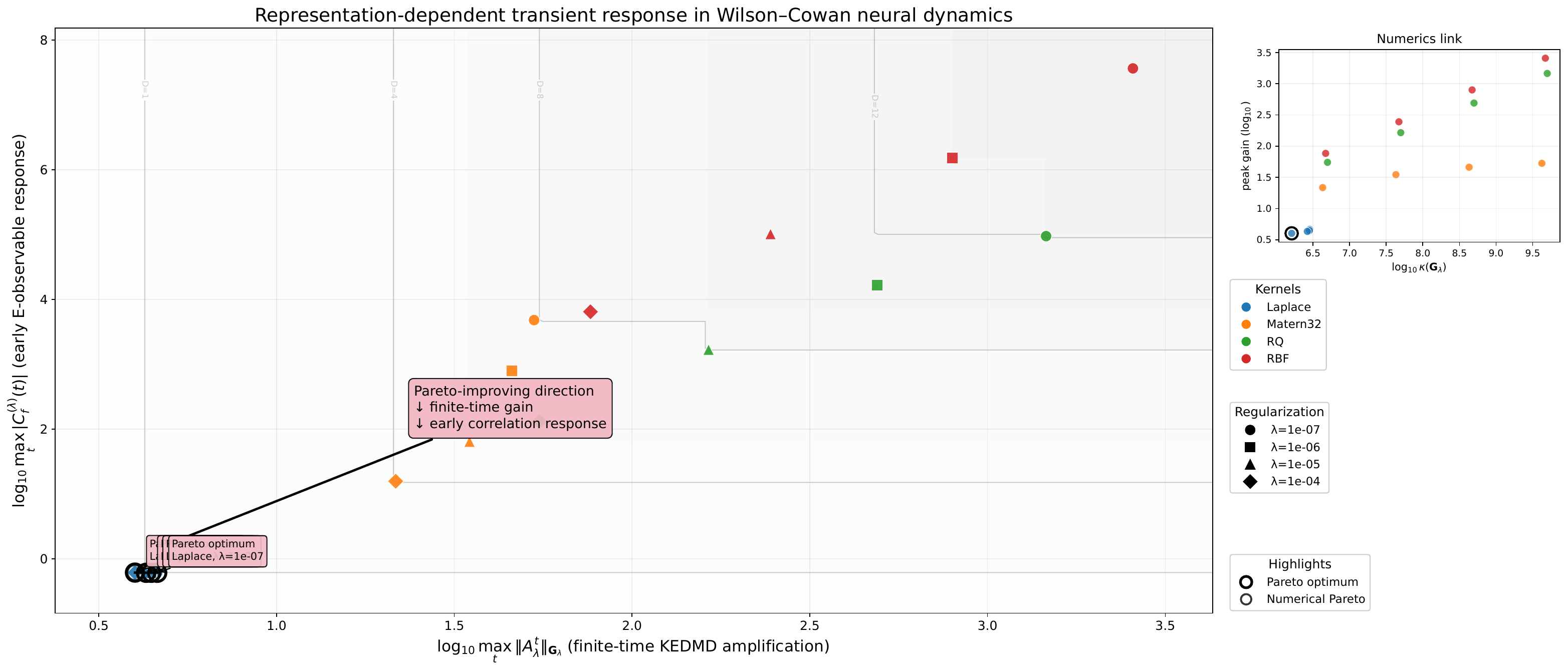}
    \caption{\textbf{Mechanistic perspective of KEDMD surrogates for Wilson--Cowan dynamics.} %Kernel representation and regularization jointly shape finite-time KEDMD amplification and observable response. See \tableref{tab:neural_observables} for the used observable.
    }
    \label{fig:pareto_W-C}
\end{sidewaysfigure}

\begin{sidewaysfigure}
    \centering
    \includegraphics[width=\linewidth]{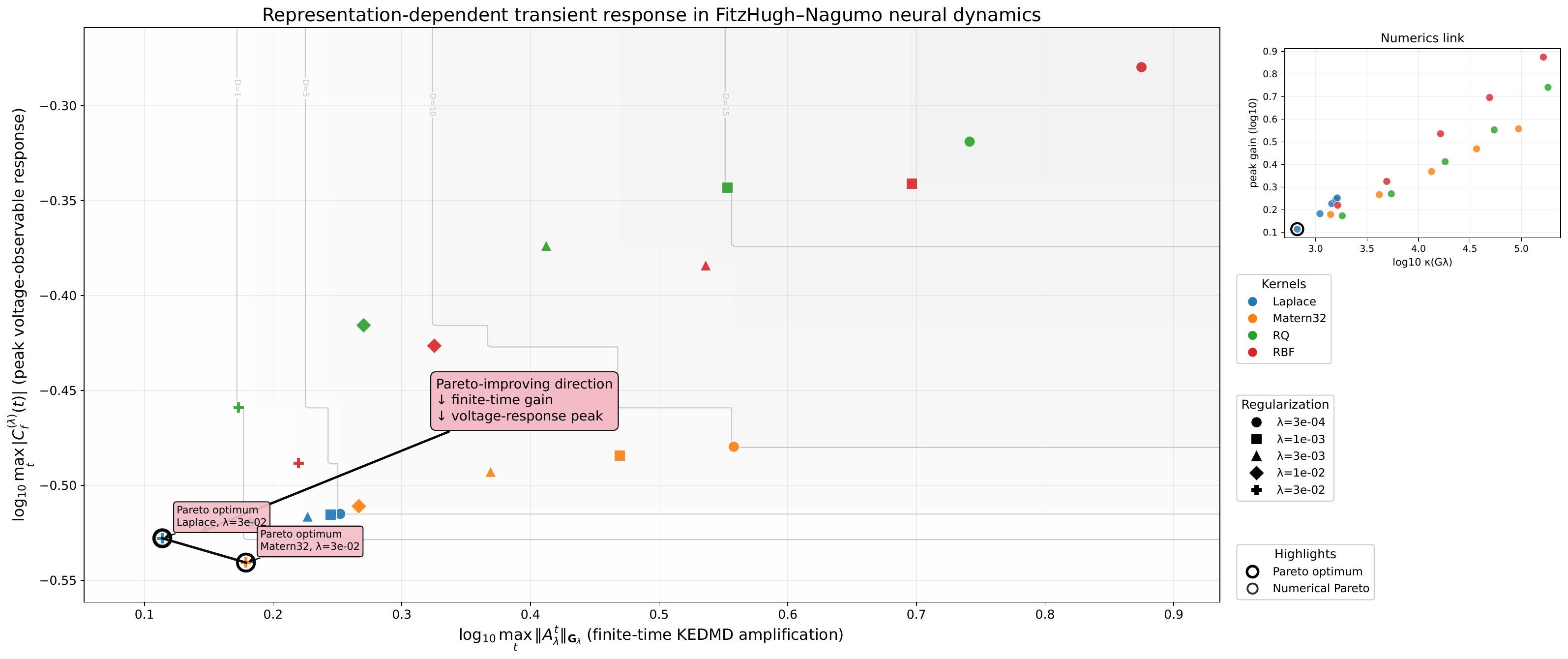}
    \caption{\textbf{Mechanistic perspective of KEDMD surrogates for FitzHugh-Nagumo dynamics.} %Kernel representation and regularization jointly shape finite-time KEDMD amplification and observable response. See \tableref{tab:neural_observables} for the used observable.
    }
\label{fig:pareto_F-N}
\end{sidewaysfigure}

This figure along with Figures \ref{fig:pareto_W-C} and \ref{fig:pareto_F-N} supports the interpretation that finite-time reliability in the learned Koopman surrogate is not determined by the underlying neural dynamics alone, but is systematically shaped by the interaction between RKHS representation geometry and regularization.

\end{document}